\documentclass[12pt]{amsart}
\usepackage{amsfonts}
\usepackage{amssymb}
\usepackage{color}
\usepackage{dsfont}
\usepackage{setspace}
\usepackage[fleqn,tbtags]{mathtools}
\usepackage{microtype}
\numberwithin{equation}{section}
\theoremstyle{plain}
 \newtheorem{theorem}{Theorem}[section]
 \newtheorem{lemma}[theorem]{Lemma}
 \newtheorem{corollary}[theorem]{Corollary}

\theoremstyle{definition}
 \newtheorem{definition}[theorem]{Definition}
 \newtheorem{example}[theorem]{Example}
 \newtheorem{remark}[theorem]{Remark}

\newcommand{\supp}{\mbox{\rm supp }}

\newcommand{\One}{\mathds{1}}

\allowdisplaybreaks

\begin{document}
\author[David Berger]{David Berger$^{*}$}
\thanks{$^{*}$Institute of Mathematical Stochastics, TU Dresden, Zellescher Weg 12--14, 01069 Dresden, Germany.
Email: \texttt{david.berger2@tu-dresden.de}.}

\author[Maximilian Strobel]{Maximilian Strobel$^{\dagger}$}
\thanks{$^{\dagger}$Institute of Mathematical Finance, Ulm University, Helmholtzstr. 18, 89081 Ulm, Germany.
Email: \texttt{maximilian.strobel@uni-ulm.de}.}
\title{Lévy semigroups on almost periodic function spaces}
\begin{abstract}
We study Lévy convolution semigroups on a class of almost periodic function spaces containing the Bohr and Stepanov classes. The initial functions may be discontinuous or unbounded. We establish that the semigroups act as contractions and are strongly continuous, and characterize their convergence to the Bohr mean by a non-lattice condition on the Lévy process. We also give conditions when the semigroup maps these functions into the Bohr almost periodic class and in consequence when convergence to the mean is uniform in the spatial variable. The analysis uses an axiomatic framework of translation-invariant function seminorms, for which we establish completeness results, classify the possible null spaces, and identify conditions ensuring that convolution is well-defined.
\end{abstract}
\maketitle
\section{Introduction}
Bohr almost periodic functions are uniform limits of trigonometric polynomials and are therefore bounded and continuous. Stepanov, Weyl and Besicovitch almost periodicity extend this approximation principle using seminorms based on integral averages, allowing discontinuous periodic functions and integrable singularities (see e.g. Bohr and F{\o}lner~\cite{BohrFølner1944} or Andres, Bersani and Grande~\cite{AndresBersaniGrande2006}). Let $L=(L_t)_{t\geq0}$ be a L\'evy process on $\mathbb R$. We consider
\[
 (P_t f)(x)=\mathbb E[f(x+L_t)]
           =\bigl(\mathcal L(-L_t)*f\bigr)(x),
\]
and address three questions:
\begin{enumerate}
\item \emph{Preservation and continuity:} On which almost periodic function spaces is $P_t$ well defined, and when does $(P_t)_{t\geq0}$ form a strongly continuous semigroup?
\item \emph{Long-time behaviour:} When does $P_t f$ converge to the Bohr mean $M(f)$, and in which sense?
\item \emph{Regularisation:} When does $P_t f$ have a Bohr almost periodic representative, even if $f$ is discontinuous or unbounded?
\end{enumerate}
\noindent
The first question requires a suitable function space setting. Seminorms based on asymptotic averages may vanish even on nonzero continuous functions with compact support. Equality in the quotient can therefore differ from a.e. equality, and seminorm convergence does not need to control local behaviour. Besides completeness of the quotient and boundedness of convolution, we have to verify that the resulting operator agrees with the classical convolution operator and is finite almost everywhere. Bruno and Pankov~\cite{BrunoPankov2000} study convolution on classical almost periodic spaces, including extension to Besicovitch completions. Picardello~\cite{Picardello2014} constructs convolution on Marcinkiewicz spaces through seminorm limits. However such extensions do not by itself identify the resulting operator with an a.e. finite classical convolution integral.\\
We introduce semi-Besicovitch function spaces $(X,\rho)$, where $\rho$ is a function seminorm satisfying assumptions on the order structure, constants and control of the $M_1$-seminorm. This class includes Stepanov, Weyl and Marcinkiewicz spaces. An additional monotone convergence condition defines the strong Besicovitch spaces. For strong Besicovitch spaces with translation-invariant seminorm, we prove completeness of the quotient and a dichotomy for the seminorm kernel. It either agrees with that of $M_1$ or consists precisely of functions, which are zero almost everywhere. In the latter case, called the $L_\infty$-type, we obtain the continuous embeddings $L_\infty\hookrightarrow X\hookrightarrow S_1$.\\
Our assumptions allow nontrivial seminorm kernels and omit the integral estimates on arbitrary sets of finite measure required by the Banach function space definition of Bennett and Sharpley~\cite{BennettSharpley1988}. The $L_\infty$-type spaces fit the broader Banach function space definition of Lorist and Nieraeth~\cite{LoristNieraeth2024} and Feichtinger's solid BF-space framework~\cite{Feichtinger2024}. A related setting, with completeness and convolution stability assumed from the start, is used by Neyt and
Sawano~\cite{NeytSawano2026}.\\
For the semigroup analysis we use the $L_\infty$-type branch. The embedding into $S_1$ ensures a.e. finiteness of classical convolution with finite measures. On translation-continuous elements we also obtain the corresponding norm estimate. We show that the functions in $AP_\rho$, the closure of the trigonometric polynomials in $X$ with respect to $\rho$, are translation-continuous and that $(P_t)_{t\geq 0}$ forms a strongly continuous contraction semigroup on $AP_\rho$.\\
The second question is related to classical convergence results for convolution powers on compact groups (see e.g. Kawada and It\^o~\cite{KawadaIto1940}). Liao~\cite{Liao2004} studies convergence of Lévy transition densities on compact connected Lie groups under additional density and nondegeneracy assumptions. For Bohr almost periodic functions, the connection is their representation as continuous functions on a compact abelian group, where the Bohr mean is Haar integration. The general $AP_\rho$ spaces may contain unbounded functions and carry a different norm, so these uniform norm statements do not directly cover our setting. Using the convolution estimates and trigonometric approximation, we extend convergence from the Bohr class to $AP_\rho$, and characterise convergence of the semigroup in $\rho$ to the Bohr mean by a non-lattice condition on the Lévy process. Note that such a convergence property fails in general for arbitrary bounded functions, even if the semigroup has very good regularisation properties, which further motivates the need of structural assumptions on the function space. This can be seen using the function in the example in Gerlach and Nittka \cite[Remark 4.8]{GerlachNittka2012}, for which the heat semigroup fails to converge.\\
The third question is related to the strong Feller property, which requires $P_t$ to map bounded measurable functions to bounded continuous functions for every $t>0$. Hawkes \cite[Theorem~2.2] {Hawkes1979} showed that for Lévy processes this is equivalent to absolute continuity of all positive-time laws. The Gamma process shows that this does not ensure Bohr almost periodicity for unbounded Stepanov almost periodic functions. N'Gu\'er\'ekata and Pankov~\cite{NguerekataPankov2008} give conditions for integral operators on Stepanov almost periodic spaces to take values in the Bohr class. We establish sufficient conditions for this mapping property on $AP_\rho$ directly within our framework. In particular, a bounded transition density at some time $t_0>0$ ensures Bohr almost periodicity of $P_t f$ for every $t\geq2t_0$, without a moment assumption on the full Lévy process. Combining this regularisation with convergence in the function-space norm gives convergence to the mean uniformly in the spatial
variable.\\
Section~2 fixes the notation. Sections~3 and~4 develop the function-space
framework and its completeness and convolution properties. Section~5
studies the Lévy semigroups, convergence to the mean and regularisation.

\section{Preliminaries and Notation}
We first state conventions, notations and definitions, which are used frequently throughout this paper.
\begin{enumerate}
    \item With $(\mathbb{R}, \mathcal{B}(\mathbb{R}), \lambda)$ we denote the one-dimensional Lebesgue-Borel space. The notion of ``a.e.'' is henceforth meant as $\lambda$-a.e. With $\delta_x$ we denote the Dirac-measure at point $x$. With finite measures $\mu$ we always mean finite nonnegative measures on $(\mathbb{R},\mathcal{B}(\mathbb{R}))$.
    \item Let $A,B$ both be real or complex Banach spaces, then by $L(A,B)$ we denote the set of bounded linear operators, mapping from $A$ to $B$. With $A'$ we denote the topological dual space of $A$.
    \item Unless stated otherwise we treat functions as mapping from $\mathbb{R}$ to $\mathbb{C}$. We define $\mathcal{M}:=\{f:\mathbb{R}\to\mathbb{C}:f \text{ is Borel-measurable}\}$. With $\mathcal{M}^+$ we define the space of non-negative Borel measurable functions. For $p\geq 1$, we define $L_p:=L_p(\mathbb{R},\mathbb{C})$ to be the space of $p$-integrable functions, where integrability is meant with respect to the Lebesgue measure $\lambda$, with its respective norm $||\cdot||_{L_p}$. In the case of $p=\infty$, $||\cdot||_{\infty}$ denotes the essential supremum. If the domain is $A\subset\mathbb{R}$ and not $\mathbb{R}$ we write $||\cdot||_{L_\infty(A)}$ for the essential supremum on $A$. Similarly $L_p^{loc}:=L_p^{loc}(\mathbb{R},\mathbb{C})$ denotes the space of locally $p$-integrable functions. With $B_b:=B_b(\mathbb{R}, \mathbb{C})$ we denote the space of Borel measurable bounded functions, with $C:=C(\mathbb{R},\mathbb{C})$ we denote the space of continuous functions, with $C_b:=C_b(\mathbb{R}, \mathbb{C})$ we denote the space of continuous bounded functions, and with $BUC:=BUC(\mathbb{R},\mathbb{C})$ the space of bounded and uniformly continuous functions. Finally with $BV:=BV(\mathbb{R},\mathbb{C})$ we denote the space of functions whose total variation on $\mathbb{R}$ is finite. 
    \item We use Bochner integration in the sense of \cite[Chapter~II, Sections~1--2]{DiestelUhl1977}, whose treatment applies to finite measure spaces without assuming completeness of the underlying measure space.
    \item Unless stated otherwise we treat all random variables and stochastic processes as one-dimensional and real valued.
    \item For a random variable $X$ we denote its distribution by $\mathcal{L}(X)$ and its Fourier transform, i.e. its characteristic function, by $\widehat{\mathcal{L}(X)}$, with the convention that $\widehat{\mathcal{L}(X)}(z)=\mathbb{E}(e^{izX})=\int_{\mathbb{R}}e^{iz x}\, \mathcal{L}(X)(dx)$.
    \item For $x\in\mathbb{R}$ the translation operator $\tau_x$ is defined as $(\tau_xf)(y)=f(x+y)$.
\end{enumerate}

\section{Semi-Besicovitch Function Spaces}
In this section we introduce semi-Besicovitch function spaces, which provides an axiomatic framework containing $L_\infty$, Stepanov, Weyl and Marcinkiewicz spaces. The defining assumptions combine monotonicity of the seminorm with control of asymptotic averages, while allowing nontrivial null spaces. This framework provides the basis for our subsequent study of almost periodic subspaces and convolution operators.
\begin{definition}
    \label{definition_semi_besicovitch}
    Let $\rho:\mathcal{M}^+\to [0,\infty]$ be a function such that
    \begin{itemize}
        \item[(B1)] $\rho(af)=a\rho(f)$ and $\rho(f+g)\leq \rho(f)+\rho(g)$ for all $a\ge 0$ and $f,g\in \mathcal{M}^+$,
         \item[(B2)] if $f(x)\leq g(x)$ a.e., then $\rho(f)\leq \rho(g)$,
         \item[(B3)] $\rho(\mathds{1}_{\mathbb{R}})<\infty$ and
         \item[(B4)] there exists a constant $C>0$ such that
         \begin{align*}
         \limsup\limits_{t\to\infty}\frac{1}{2t}\int_{-t}^tf(s)\,ds\leq C\rho(f)
        \end{align*}
        for all $f\in \mathcal{M}^+$.  
    \end{itemize}
    If all these conditions hold true we call $\rho$ a \emph{Besicovitch function semi-norm}.
\end{definition}
\begin{definition}
    Let $\rho:\mathcal{M}^+\to [0,\infty]$ be a Besicovitch function semi-norm. The function space
    \begin{align*}
    X:=X(\rho):=\{f\in \mathcal{M}:\rho(|f|)<\infty\}
    \end{align*}
    is a vector-space with semi-norm $\|f\|_{X}:=\rho(|f|)$. We define
    \begin{align*}
        N_\rho:=\{f\in X: \rho(|f|)=0\}
    \end{align*}
    and equip the quotient space $X/ N_\rho$ with the norm induced by $\rho$. It is clear that $X/N_\rho$ is then a normed space. 
\end{definition}
\noindent
From now on, whenever Banach space arguments are used, they are understood to be used on the corresponding quotient space $X/N_\rho$, once its completeness has been established in Section 4.\\
It is clear that $(L_\infty, ||\cdot||_{\infty})$ is a complete semi-Besicovitch space. Next we will give further examples, which will be of great importance throughout the paper. These examples will lead to well-established notions of almost periodicity, as will be covered in Section~5.

\begin{example}[Marcinkiewicz spaces]
    Let $p\in [1,\infty)$, then 
    \begin{align*}
        ||f||_{M_p}=\left(\limsup\limits_{t\to\infty}\frac{1}{2t}\int_{-t}^t|f(s)|^p\,ds\right)^{1/p}
    \end{align*}
    defines the \emph{($p$-)Marcinkiewicz semi-norm} and
    \begin{align*}
        M_p:=\{f\in L_p^{loc}:||f||_{M_p}<\infty\}
    \end{align*}
    is called the \emph{($p$-)Marcinkiewicz space}. Properties (B1)-(B3) are immediately clear for $M_p$.\\
    An application of Hölder's inequality yields
    \begin{align*}
        ||\cdot||_{M_1}\leq ||\cdot||_{M_p},
    \end{align*}
    and hence $M_p\subset M_1$, which shows that (B4) holds and $M_p$ is a semi-Besicovitch space. Note that $M_p$ is in general not a normed space, as it is quite obvious that for $f\in L_p$ we have
        \begin{align*}
        \|f\|_{M_p}^p=\limsup_{T\to \infty}\frac{1}{2T}\int_{-T}^T |f(s)|^pds\leq\limsup_{T\to\infty}\frac{1}{2T}\|f\|^p_{L_p}=0.
        \end{align*}
    It can however be shown that the quotient space $M_p/N_{M_p}$ is a Banach space (see e.g. \cite[Proposition 2.19]{Corduneanu2009} or \cite[Chapter II, §2, pp. 54--57]{BohrFølner1944}).
\end{example}

\begin{example}[Stepanov spaces]
    Let $p\in [1,\infty)$, then
    \begin{align*}
    ||f||_{S_p}:=\left(\sup\limits_{t\in\mathbb{R}}\int_{t}^{t+1}|f(x)|^p\,dx\right)^{1/p}
    \end{align*}
    defines the \emph{($p$-)Stepanov semi-norm} and 
    \begin{align*}
        S_p:=\{f\in L_p^{loc}:||f||_{S_p}<\infty\}    
    \end{align*}
    is called the \emph{($p$-)Stepanov space}. It can be shown that $S_p$ is complete (see e.g. \cite[Section 2.5]{Corduneanu2009} or \cite[Chapter II, §1, pp. 51--53]{BohrFølner1944}). Again properties (B1)-(B3) are immediate. To see (B4) we estimate
    \begin{align*}
        &\limsup\limits_{t\to\infty}\frac{1}{2t}\int_{-t}^t|f(s)|^p\,ds\leq \limsup\limits_{t\to\infty}\frac{1}{2t}\int_{-\lfloor t\rfloor -1}^{\lfloor t\rfloor +1}|f(s)|^p\, ds\\
        &\leq \limsup\limits_{t\to\infty} \frac{\lfloor t \rfloor +1}{t} \sup\limits_{x\in\mathbb{R}}\int_x^{x+1}|f(s)|^p\,ds =||f||_{S_p}^p.
    \end{align*}
    This gives the following relation
    \begin{align*}
        ||f||_{M_p}^p\leq||f||_{S_p}^p\leq ||f||^p_{L_p}.
    \end{align*}
    Another quick application of Hölder's inequality yields
    \begin{align*}
        ||\cdot||_{S_1}\leq ||\cdot||_{S_p}
    \end{align*}
    and hence $S_p\subset S_1.$
\end{example}
\begin{example}[Weyl spaces]
    Let $p,r\in [1,\infty)$ and define
    \begin{align*}
        ||f||_{S_{p,r}}:=\sup\limits_{x\in\mathbb{R}}\left(\frac{1}{r}\int\limits_{[x,x+r]}|f(s)|^p\,ds\right)^{1/p}
    \end{align*}
    and $S_{p,r}:=\{f\in L_p^{loc}: ||f||_{S_{p,r}}<\infty\}$. It is easy to see that
    \begin{align}\label{ineq_weyl}
        \frac{1}{r}||f||_{S_p}^p\leq ||f||_{S_{p,r}}^p\leq \frac{\lfloor r\rfloor +1}{r}||f||_{S_p}^p,
    \end{align}
    hence $S_p$ and $S_{p,r}$ coincide as sets for all $r\in [1,\infty)$. \\
    We define now
    \begin{align*}
    W_p:=\{f\in L_p^{loc}:||f||_{W_p}:=\limsup\limits_{r\to\infty}||f||_{S_{p,r}}<\infty\}    
    \end{align*}
    and call these spaces \emph{($p$-)Weyl spaces}, since they lead to the notion of Weyl almost periodicity. Again (B1)-(B3) are immediately clear. To prove (B4) we estimate for $t\geq 1$ 
    \begin{align*}
        &\frac{1}{2t}\int\limits_{[-t,t]}|f(s)|^p\,ds\leq \frac{1}{t}\max\left\{\int\limits_{[-t,0]}|f(s)|^p\,ds, \int\limits_{[0,t]}|f(s)|^p\,ds\right\}\\
        &\leq \frac{1}{t}\sup\limits_{x\in\mathbb{R}}\int\limits_{[x,x+t]}|f(s)|^p\,ds=||f||_{S_{p,t}}^p.
    \end{align*}
    Taking the $\limsup$ as $t\to\infty$ we get $||f||_{M_p}\leq ||f||_{W_p}$, so (B4) is true for $W_p$. Note further that (\ref{ineq_weyl}) gives that $S_p=S_{p,r}=W_p$ as sets for all $r,p\in[1,\infty)$. The semi-norms however can behave differently. We obtain
    \begin{align*}
        ||f||_{M_p}^p\leq ||f||_{W_p}^p\leq ||f||_{S_p}^p. 
    \end{align*}
    Note that Weyl spaces are in general not complete (see, e.g. \cite[Chapter II, §3, p. 58]{BohrFølner1944}).
\end{example}
\begin{remark}\label{remark_3_6}
    The examples above illustrate two differences from Banach function spaces in the sense of Bennett and Sharpley \cite[Definition I.1.1]{BennettSharpley1988}. For $M_p$ and $W_p$, the seminorms vanish on nonzero compactly supported functions, which cannot happen for a Banach function space. The Stepanov spaces $S_p$ satisfy the classical Fatou property  (i.e. for $(f_n)_{n\in\mathbb{N}}\subset X$, $\sup\limits_{n\in\mathbb{N}}\rho(|f_n|)<\infty$ with $0\leq f_n\uparrow f$ implies $f\in X$ and $\rho(|f_n|)\uparrow \rho(|f|)$) but fail the required integral estimate on arbitrary measurable sets of finite measure. More precisely Banach function spaces have the property that for all $E\in\mathcal{B}(\mathbb{R})$ with $\lambda(E)<\infty$ it holds
    \begin{align*}
        \int_E|f(x)|\,dx \leq C_E \rho(|f|) \qquad \forall f\in X,
    \end{align*}
    and some $C_E>0$. That this does not hold for $S_1$ shows the following example. Take $E=\bigcup_{n=1}^\infty [n,n+2^{-n}]$ and define $f(x)=\sum_{n=1}^\infty 2^n \One_{[n,n+2^{-n}]}(x)$. Then $\int_n^{n+2^{-n}}f(x)\,dx=1$ for all $n\in\mathbb{N}$, $f\in S_1$ with $||f||_{S_1}\leq 2$ and $\lambda(E)=1$. However $\int_Ef(x)\,dx=\infty$, so the above inequality cannot hold for any $C_E>0$. Thus $S_1$ is not a Banach function space in the sense of Bennett and Sharpley. The argument for general $p\geq 1$ is similar. 
\end{remark}
\begin{lemma}\label{lemma_embedding_X}
    Let $(X,\rho)$ be a semi-Besicovitch function space. Then
    \begin{align*}
        L_\infty\hookrightarrow X\hookrightarrow M_1.
    \end{align*}
\end{lemma}
\begin{proof}
    Let $f\in L_\infty$, then $|f|\leq \|f\|_\infty \mathds{1}_\mathbb{R}$ a.e. We obtain by (B2) and (B1) that
    \begin{align*}
    \rho(|f|)\leq \rho(\|f\|_\infty \mathds{1}_\mathbb{R})=\|f\|_\infty\rho(\mathds{1}_\mathbb{R}),
    \end{align*}
    which implies that $L_\infty\hookrightarrow X$. That $X\hookrightarrow M_1$, is immediate from (B4). 
\end{proof}

\begin{definition}
    \label{definition_strong_besicovitch}
    Let $\rho$ be a Besicovitch function semi-norm and assume that the following condition holds true:
    \begin{itemize}
    \item[(B5)] If $(f_n)_{n\in \mathbb{N}}\subset \mathcal{M}^+$ and $f_n\uparrow f$ pointwise a.e. and $\lim\limits_{n\to\infty}||f_n-f||_{M_1}=0$, then $\rho(f_n)\to \rho(f)$.
    \end{itemize}
    In this case we call $\rho$ a \emph{strong Besicovitch function semi-norm} and the corresponding space $(X,\rho)$ a \emph{strong Besicovitch function space}.
\end{definition}
\begin{remark}
    \begin{enumerate}
        \item The reason why we weaken the classical Fatou property (c.f. Remark \ref{remark_3_6}) is that it already fails on $M_1$. Take e.g. $f_n:=\One_{[-n,n]}$, $f:=\One_\mathbb{R}$, then $||f_n||_{M_1}=0$ for all $n\in\mathbb{N}$ but $||f||_{M_1}=1$. This sequence does not satisfy the additional $M_1$ convergence assumption in (B5), because $||f_n-f||_{M_1}=1$ for all $n\in\mathbb{N}$.
        \item Since for $L_\infty$ as well as for $S_p$ it holds $0\leq f_n\uparrow f$ a.e. implies $||f_n||_{\infty}\uparrow ||f||_{\infty}$ ($||f_n||_{S_p}\uparrow ||f||_{S_p}$ respectively), (B5) is immediate for them and thus both are strong Besicovitch function spaces.
        \item While $M_1$ obviously satisfies (B5), this is not the case for $M_p$ for $p> 1$, which will be made rigorous in Section~4.
        \item Also $W_1$ does in general not satisfy (B5). This will also be made rigorous in Section~4. 
    \end{enumerate}
    
\end{remark}

\section{Structural Properties of Translation-invariant strong Besicovitch function spaces}
\subsection{Dichotomy}
Before we study the problem of completeness of strong Besicovitch function spaces, we analyse what the seminorm kernel $N_\rho$ looks like.\\ For example, let $B\subset \mathbb{R}$ be a bounded Borel set with $\lambda(B)>0$.  Define the semi-norm $\rho_B(f):=\|f\mathds{1}_{B}\|_\infty +\|f\|_{M^1}$. It is immediately clear that $\rho_B$ satisfies assumptions (B1)-(B5), but $\rho_B(\mathds{1}_B) \geq ||\One_B||_{\infty}=1$ and $\rho_B(\mathds{1}_{[-n,n]\setminus B})=0$ for all $n\in \mathbb{N}$. So we see that $\{f\in L_{\infty}: f=0 \text{ a.e.}\}\subsetneq \{f\in X: \rho_B(|f|)=0\}\subsetneq \{f\in M_1: ||f||_{M_1}=0\}$. In the case that the seminorm is translation invariant, we only obtain two different cases.\\
If not mentioned otherwise, we will from now on assume that the function spaces we work with are translation invariant in the sense that for all $x\in\mathbb{R}$ and $f\in\mathcal{M}^+$ it holds $\rho(\tau_xf)=\rho(f)$.

\begin{theorem}
\label{Dichotomy_BS}
    Let $(X,\rho)$ be a strong Besicovitch function space with a translation-invariant seminorm. Then exactly one of the following cases occurs.
    \begin{enumerate}
        \item If there exists an open $B\subset \mathbb{R}$ with $B\ne \emptyset$, but $\rho(\One_{B})=0$, then
        \begin{align*}
            \{f\in X: \rho(|f|)=0\} = \{f\in M_1: ||f||_{M_1}=0\},
        \end{align*}
        i.e. for $f,g\in M_1$ we have that $||f-g||_{M_1}=0$ if and only if $\rho(|f-g|)=0$.
        \item If $\rho(\One_B)>0$ for all open sets $B\subset\mathbb{R}$ with $B\ne \emptyset$, then 
        \begin{align}\label{eq_dichotomy}
            \rho(\One_C)>0 \; \forall C\in\mathcal{B}(\mathbb{R}) \text{ with } \lambda(C)>0
        \end{align}
        and
        \begin{align*}
            \{f\in X: \rho(|f|)=0\} = \{f\in X: f=0 \text{ a.e.}\},
        \end{align*}
        i.e. for $f,g\in X$ we have that $f=g$ a.e. if and only if $\rho(|f-g|)=0$.
    \end{enumerate}
\end{theorem}
\begin{proof}
    Assume first that there exists an open set $B\subset\mathbb R$ with $B\ne \emptyset$, but $\rho(\One_B)=0$. Since $\rho$ is translation invariant and for all compact sets $K\subset\mathbb R$ we can find a finite subcover consisting of translated sets of $B$, it follows from (B1) and (B2) that $\rho(\One_K)=0$ for all compact sets $K\subset\mathbb{R}$. Again by (B1) and (B2) it follows that $\rho(f)=0$ for all $f\in \mathcal{M}^+$, which are compactly supported and bounded. Now if $f\in M_1\cap \mathcal{M}^+$ is compactly supported, then $f_n:=f\land n \uparrow f$ a.e. as $n\to\infty$ and $||f_n||_{M_1}=||f||_{M_1}=0$, hence $||f_n-f||_{M_1}\underset{n\to\infty}{\longrightarrow}0$. Using (B5) we therefore get $\rho(f)=0$ and in particular $f\in X$.\\
    Now let $f\in M_1$ with $||f||_{M_1}=0$. Then 
    \begin{align*}
        ||\, |f|-|f|\One_{[-n,n]}||_{M_1}\leq ||f||_{M_1}=0,
    \end{align*}
    so that $|f|\One_{[-n,n]}$ converges in $M_1$ to $|f|$. Since it also converges from below to $|f|$ we see from (B5) 
    \begin{align*}
        \rho(|f|)=\lim\limits_{n\to\infty}\rho(|f|\One_{[-n,n]})=0
    \end{align*}
    and in particular $f\in X$. Hence $f\in M_1$ with $||f||_{M_1}=0$ implies $f\in X$ with $\rho(|f|)=0$. That $f\in X$ with $\rho(|f|)=0$ implies $f\in M_1$ with $||f||_{M_1}=0$ is clear from (B4).\\
    Now assume that $\rho(\One_B)>0$ for all open $B\ne \emptyset$. For the proof of (\ref{eq_dichotomy}), assume that there exists a $C\in\mathcal{B}(\mathbb{R})$ with $\rho(\One_C)=0$ but $\lambda(C)>0$. Since $C=\bigcup_{n\in\mathbb{Z}}(C\cap [n,n+1))$ and both $\rho$ as well as $\lambda$ are translation invariant, there exists a $D\in \mathcal{B}(\mathbb{R})$ with $D\subset [0,1], \rho(\One_D)=0$ and $\lambda(D)>0$.\\
    Since $\rho$ is translation invariant, we obtain for $x_1,...,x_n\in\mathbb{R}$
    \begin{align*}
        \rho(\One_{\bigcup_{k=1}^n}(D+x_k))\leq \sum_{k=1}^n \rho(\One_{D+x_k})=0.
    \end{align*}
    If $I\subset\mathbb{R}$ is countable and bounded, then there exists a sequence of finite $I_n\subset \mathbb{R}$ with $I_n\uparrow I$ and hence $\One_{D+I_n}\uparrow \One_{D+I}$ a.e. and in $M_1$, since $D+I$ is bounded. From (B5) we conclude that
    \begin{align}\label{eq_dichotomy_2}
        \rho(\One_{D+I})=0 \quad \forall I\subset\mathbb{R} \text{ countable and bounded.} 
    \end{align}
    Next define $\mu:\mathcal{B}(\mathbb{R})\to [0,\infty]$ by 
    \begin{align*}
        \mu(A):=\sup\limits_{I\subset \mathbb{R} \text{ countable}} \lambda(A\cap (D+I)).
    \end{align*}
    Observe that the supremum is actually attained, since for an approximating sequence $(I_n)_{n\in\mathbb{N}}$ of countable sets, $\bigcup_{n\in\mathbb{N}}I_n$ is still countable. Using this, it is easy to see that $\mu$ is $\sigma$-additive with $\mu(\emptyset)=0$. Since $\lambda$ is translation invariant, so is clearly $\mu$. Since $\mu(A)\leq \lambda(A)$ for all $A\in\mathcal{B}(\mathbb{R})$, $\mu$ must be a constant multiple of $\lambda$, and by taking $I=\{0\}$ we see that 
    \begin{align*}
        0<\lambda(D)\leq \mu(D) \leq \lambda(D)<\infty,
    \end{align*}
    and obtain $\mu=\lambda$. Now let $\emptyset\ne A\subset (0,1)$ be open and $I_A\subset\mathbb{R}$ be countable such that 
    \begin{align}\label{eq_dichotomy_3}
        0<\lambda(A)=\mu(A)=\lambda(A\cap (D+I_A)).
    \end{align}
    Since $A,D\subset [0,1]$ we can choose $I_A\subset [-1,1]$. From (\ref{eq_dichotomy_2}) we see that
    \begin{align*}
        \rho(\One_{A\cap (D+I_A)})\leq \rho(\One_{D+I_A})=0.
    \end{align*}
    From (\ref{eq_dichotomy_3}) we conclude $\lambda(A\setminus (A\cap (D+I_A)))=0$ and hence $\rho(\One_{A\setminus (A\cap (D+I_A))})=\rho(0)=0$ by (B1) and (B2). From (B2) we then obtain
    \begin{align*}
        \rho(\One_A)\leq \rho(\One_{A\cap (D+I_A)})+\rho(\One_{A\setminus (A\cap (D+I_A))})=0,
    \end{align*}
    so that $\rho(\One_A)=0$ although $A\ne \emptyset$ is open. This contradicts the assumption and we conclude that (\ref{eq_dichotomy}) is true.\\
    Now let $f\in X$ with $\rho(|f|)=0$. For $\varepsilon>0$ consider $A_\varepsilon:=\{|f|>\varepsilon\}$. Then
    \begin{align*}
        \varepsilon \rho(\One_{A_\varepsilon})=\rho(\varepsilon \One_{A_\varepsilon})\leq \rho(|f|)=0,
    \end{align*}
    so that $\rho(\One_{A_\varepsilon})=0$ and hence $\lambda(A_\varepsilon)=0$ by (\ref{eq_dichotomy}). Since $\varepsilon>0$ was arbitrary, we conclude $f=0$ a.e. Conversely, if $f\in X$ with $f=0$ a.e. then $\rho(|f|)=0$ by (B1) and (B2), thus finishing the proof.
\end{proof}

\begin{definition}
    Let $(X,\rho)$ be a translation-invariant strong Besicovitch function space, then we call $(X,\rho)$ an \emph{$M_1$-Besicovitch space} if (i) in Theorem \ref{Dichotomy_BS} holds and we call $(X,\rho)$ an \emph{$L_\infty$-Besicovitch space} if (ii) in Theorem \ref{Dichotomy_BS} holds.
\end{definition}
\noindent
Examples for $L_\infty$-Besicovitch spaces are Stepanov spaces $S_p$. As we will see in Remark \ref{remark_completeness_L_infty}, every translation-invariant strong Besicovitch space with $X\subset S_1$ is an $L_\infty$-Besicovitch space. An example for an $M_1$-Besicovitch spaces is obviously the space $M_1$ itself.\\
In the case of $p>1$, the spaces $M_p$ do not satisfy (B5). To see that, we define the function
\begin{align*}
    f(x)=\begin{cases}
    k & \text{if }x\in [k,k+\frac{1}{k^p}) \text{ for some }k\in\mathbb{N},\\
    0&\textrm{otherwise}.
    \end{cases}
\end{align*}
Fix $n\in \mathbb{N}$ and calculate
\begin{align*}
    \frac{1}{2n}\int\limits_{-n}^n f^p(x)\,dx=\frac{1}{2n}\sum\limits_{k=1}^{n-1} \int\limits_{[k,k+\frac{1}{k^p})} k^p\,dx=\frac{n-1}{2n}\underset{n\to\infty}{\longrightarrow}\frac{1}{2} 
\end{align*}
and
\begin{align*}
    \frac{1}{2n}\int\limits_{-n}^n f(x)\,dx=\frac{1}{2n}\sum\limits_{k=1}^{n-1} \int\limits_{[k,k+\frac{1}{k^p})} k\,dx=\frac{1}{2n}\sum\limits_{k=1}^{n-1}k^{1-p}\underset{n\to\infty}{\longrightarrow} 0,
\end{align*}
by the Lemma of Cesàro. This shows that 
\begin{align*}
    \{f\in M_p:\|f\|_{M_p}=0\}\subsetneq \{f\in M_p:\|f\|_{M_1}=0\}.
\end{align*}
It is easily seen that the $M_p$-seminorm is translation invariant. Hence, $M_p$ cannot be an $M_1$-Besicovitch space by Theorem \ref{Dichotomy_BS}, and since $||\One_{(0,1)}||_{M_p}=0$ it cannot be an $L_\infty$-Besicovitch space either. Hence $M_p$ is not a strong Besicovitch function space for $p>1$, but only a semi Besicovitch function space. \\
The next lemma constructs an example of an $M_1$-Besicovitch space, which is different from $M_1$.

\begin{lemma}
\label{Non-uniqueness_M_1_Besicovitch}
    Define
    \begin{align*}
        L_\infty^{M_1}&:=L_\infty+\text{Ker}(M_1)=\{h+g:\,h\in L_\infty,\,g\in M_1,\,\|g\|_{M_1}=0\},\\
        \rho_M(f)&:=\inf\{||h||_\infty:\,h\in L_\infty,\,\|f-h\|_{M_1}=0\}, \qquad \forall f\in \mathcal{M}^+
    \end{align*}
   with the usual convention that $\inf \emptyset=\infty$. Then $\rho_M(|f|)<\infty$ if and only if $f\in L_\infty^{M_1}$ and $(L_\infty^{M_1},\rho_M)$ is an $M_1$-Besicovitch space.
\end{lemma}
\begin{proof}
    It is easily seen that for $f\in \mathcal{M}$ we have $f\in L_\infty^{M_1}$ if and only if $|f|\in L_\infty^{M_1}$. Since also $|f|\in L_\infty^{M_1}$ if and only if $\rho_M(|f|)<\infty$, we obtain the first claim. We now show that $(L_\infty^{M_1},\rho_M)$ is an $M_1$-Besicovitch space.\\
    It is obvious that (B1),\,(B3) and (B4) hold true. Furthermore it follows directly from the translation-invariance property of $||\cdot||_\infty$ and $||\cdot||_{M_1}$, that $\rho_M$ is translation-invariant. Moreover since $\rho_M(\One_{(0,1)})=0$, we see that we are in case (i) of Theorem \ref{Dichotomy_BS}, if we can show that $\rho_M$ satisfies (B2) and (B5).\\
    In order to prove (B2) assume first that $g\in L_\infty^{M_1}$ such that $g\geq 0$. We know that there exists a sequence $(\tilde{g}_n)_{n\in \mathbb{N}}\subset L_\infty$ such that
    \begin{align*}
        \|\tilde{g}_n\|_{\infty}\leq \rho_M(g)+ 2^{-n} \text{ and }\|g-\tilde{g}_n\|_{M_1}=0
    \end{align*}
    for all $n\in \mathbb{N}$. Define
    \begin{align*}
        g_n:=|\tilde{g}_n|\wedge g
    \end{align*}
    It is easy to see that $g_n\leq |\tilde{g}_n|$ and $|g-g_n|\leq |g-\tilde{g}_n|$, which implies that
    \begin{align*}
        \|g-g_n\|_{M_1}=0
    \end{align*}
    and
    \begin{align*}
        \rho_M(g)\leq\|g_n\|_\infty\leq \|\tilde{g}_n\|_{\infty}\leq \rho_M(g) + 2^{-n},
    \end{align*}
    which implies that $\lim\limits_{n\to \infty}\|g_n\|_\infty=\rho_M(g)$. We have shown for $f\geq 0$ and $f\in L_\infty^{M_1}$ that
    \begin{align}\label{eq_example_m1}
        \rho_M(f)=\inf\{||h||_\infty:\,h\in L_\infty,\,0\leq h\leq f ,\,\|f-h\|_{M_1}=0\}.
    \end{align}
    Let $f,g\in \mathcal{M}^+$, and $f\leq g$ a.e. If $\rho_M(g)=\infty$, then $\rho_M(f)\leq \rho_M(g)$ is immediate, so we only have to look at the case $\rho_M(g)<\infty$ and thus $g\in L_\infty^{M_1}$. Fix a sequence $(g_n)_{n\in \mathbb{N}}\subset L_\infty$ such that $0\leq g_n\leq g$, $\|g-g_n\|_{M_1}=0$ and $2^{-n}+\rho_M(g)\geq \|g_n\|_\infty$ for all $n\in \mathbb{N}$. Set $f_n:=g_n\wedge f$ for all $n\in \mathbb{N}$.  It is easy to see that
    \begin{align*}
        |f_n-f|=|g_n\wedge f-f\wedge g|\leq |g_n-g|\wedge f \text{ and } f_n\leq g_n
    \end{align*}
    which implies that $\|f_n-f\|_{M_1}=0$ and 
    \begin{align*}
       \rho_M(f)\leq  \|f_n\|_\infty\leq \|g_n\|_\infty\leq \rho_M(g)+2^{-n}   
    \end{align*}
    By taking the infimum over all $n\in \mathbb{N}$ we conclude that $\rho_M(f)\leq \rho_M(g)$, which shows that (B2) holds true.\\
    Now we come to the proof of (B5). Let $(f_n)_{n\in \mathbb{N}}\subset \mathcal{M}^+$ and $f\in \mathcal{M}^+$ satisfy $f_n\geq 0$, $f_n\uparrow f$ and $\lim\limits_{n\to\infty}\|f_n-f\|_{M_1}=0$. We first note that by (B2) $\lim\limits_{n\to\infty}\rho_M(f_n)$ exists, as $f_n$ is increasing and
    \begin{align*}
        \lim\limits_{n\to\infty}\rho_M(f_n)\leq \rho_M(f).
    \end{align*}
    If $\lim\limits_{n\to\infty}\rho_M(f_n)=\infty$, then (B5) is trivially true. So we just have to consider the case $\lim\limits_{n\to\infty}\rho_M(f_n)<\infty$. Then $f_n\in L_\infty^{M_1}\subset M_1$ for all $n\in\mathbb{N}$. Since $f_n$ converges in $M_1$ to $f$, we conclude that $f\in M_1$ too.
    Let $\varepsilon>0$, then by (\ref{eq_example_m1}) for every $n\in\mathbb{N}$ we can choose $\tilde{h}_n\in L_\infty$ in a way such that $0\leq \tilde{h}_n\leq f_n$, $||f_n-\tilde{h}_n||_{M_1}=0$ and $||\tilde{h}_n||_\infty\leq \rho_M(f_n)+\varepsilon$. For every $n\in\mathbb{N}$ we now set
    \begin{align*}
        h_1:=\tilde{h}_1 \textrm{ and }h_n:=h_{n-1}\vee \tilde{h}_n.
    \end{align*}
    Define $h:=\lim\limits_{n\to\infty}h_n$, then $h_n\uparrow h$ and $h_n\leq f_n\leq f$, which implies $h\leq f$. We furthermore see that
    \begin{align*}
        |f_n-h_n|=f_n-h_n\leq f_n-\tilde{h}_n=|f_n-\tilde{h}_n|,
    \end{align*}
    which gives $\|f_n-h_n\|_{M_1}=0$. Since it is obvious that $h_n\in L_\infty$, we obtain 
    \begin{align*}
        &\rho_M(f_n)\leq \|h_n\|_{\infty}=\|\tilde{h}_n\vee h_{n-1}\|_\infty= \|\tilde{h}_n\|_\infty\vee\|h_{n-1}\|_\infty=...=\max\limits_{k\leq n}||\tilde{h}_k||_\infty\\
        \leq& \max\limits_{k\leq n}\rho_M(f_k)+\varepsilon\underset{(B2)}{=}\rho_M(f_n)+\varepsilon,
    \end{align*}
    and thus $\lim\limits_{n\to\infty}\rho_M(f_n)\leq \lim\limits_{n\to\infty}||h_n||_\infty\leq\lim\limits_{n\to\infty}\rho_M(f_n)+\varepsilon<\infty$. The fact that $0\leq h_n\uparrow h$ ensures thus that $\lim\limits_{n\to\infty}||h_n||_\infty=||h||_\infty<\infty$ and hence $h\in L_\infty$. Furthermore because $h_n\uparrow h \leq f$ we get $||f-h||_{M_1}\leq ||f-h_n||_{M_1}\leq ||f-f_n||_{M_1}+||f_n-h_n||_{M_1}\underset{n\to\infty}{\longrightarrow}0$ and thus
    \begin{align*}
        \rho_M(f)\leq ||h||_\infty = \lim\limits_{n\to\infty}||h_n||_\infty \leq \lim\limits_{n\to\infty}\rho_M(f_n)+\varepsilon \leq \rho_M(f)+\varepsilon.
    \end{align*}
    Since $\varepsilon>0$ was taken arbitrarily, we get $\lim\limits_{n\to\infty}\rho_M(f_n)=\rho_M(f)$. So (B5) is satisfied, which shows that $L_\infty^{M_1}$ is an $M_1$-Besicovitch space.
\end{proof}
\noindent
In order to show $L_\infty^{M_1}\subsetneq M_1$ choose $f(x):=-\log(x)$ for $x\in (0,1]$ and $1$-periodically extent $f$ to all of $\mathbb{R}$. Then $||f||_{M_1}=-\int_0^1\log(x)\,dx=1$ and for any $h\in L_\infty$ we have $|f-h|\geq (f-||h||_\infty)_+$ a.e. and thus $||f-h||_{M_1}\geq e^{-||h||_{\infty}}>0$, which yields $f\notin L_\infty^{M_1}$.

\subsection{Completeness}
 We now show that $M_1$-Besicovitch spaces as well as $L_\infty$-Besicovitch spaces are always complete. For $L_\infty$-Besicovitch spaces, we can even prove that they always embed continuously into $S_1$. So $S_1$ is the largest $L_\infty$-Besicovitch space.

\begin{theorem}
\label{Completeness_M_1_SBS}
Let $(X,\rho)$ be an $M_1$-Besicovitch space. The space $X$ is complete, i.e. the space
\begin{align*}
X/\{f\in X:||f||_{M_1}=0\}
\end{align*}
is a Banach space with norm $\|[f]\|_X:=\rho(|f|)$.
\end{theorem}
\begin{proof}
The proof follows closely the arguments of \cite[Chapter II, §2, pp. 54--57]{BohrFølner1944}.
Let $(f_n)_{n\in \mathbb{N}}$ be a sequence such that 
\begin{align*}
\sum\limits_{k=1}^\infty \|f_k\|_X<\infty.
\end{align*}
Then obviously
\begin{align*}
\sum\limits_{k=1}^\infty \||f_k|\|_X=\sum\limits_{k=1}^\infty \|f_k\|_X<\infty.
\end{align*}
Since $X\hookrightarrow M_1$, we know that $(f_n)_{n\in\mathbb{N}}\subset M_1$. Let $k\in\mathbb{N}$, then, by the definition of the $\limsup$, there exists $N_k\in\mathbb{N}$ such that
\begin{align*}
    \frac{1}{2T}\int\limits_{(-T,T)}|f_k(x)|\,dx\leq ||f_k||_{M_1}+2^{-k} \qquad\forall T>N_k
\end{align*}
We now choose the sequence $(T_n)_{n\in\mathbb{N}}\subset(0,\infty)$ recursively with $T_0:=0$ and such that $T_{n}>\max\{T_{n-1}+1,N_{n+1}\}$ for all $n\in\mathbb{N}$ and $T_n\uparrow \infty$. This gives $T_{n-1}> N_n$ for all $n\geq 2$. We define
\begin{align*}
h=\sum\limits_{n=1}^\infty\mathds{1}_{[-T_n,T_n]\setminus [-T_{n-1},T_{n-1}]} \sum\limits_{k=1}^{n} |f_k|
\end{align*}
and for $m\in\mathbb{N}$ we set
\begin{align*}
h_m:=\sum\limits_{k=1}^{m} |f_k|\mathds{1}_{\mathbb{R}\setminus[-T_{m-1},T_{m-1}]}+\sum\limits_{n=1}^{m-1}\mathds{1}_{[-T_n,T_n]\setminus [-T_{n-1},T_{n-1}]} \sum\limits_{k=1}^{n} |f_k|.
\end{align*}
For almost every $x\in\mathbb{R}$ there exists exactly one $N_x\in\mathbb{N}$ such that $x\in [-T_{N_x}, T_{N_x}]\setminus[-T_{{N_x}-1}, T_{{N_x}-1}]$ hence $h(x)=\sum_{k=1}^{N_x}|f_k(x)|$ and for $m\in\mathbb{N}$
\begin{align*}
    h_m(x)=
    \begin{cases}
        \sum_{k=1}^{N_x}|f_k(x)| &\text{ if } {N_x}\leq m-1,\\
        \sum_{k=1}^m|f_k(x)| &\text{ if } {N_x}>m-1.
    \end{cases}
\end{align*}
Hence, $h_m(x)\uparrow h(x)$ as $m\to\infty$ and furthermore
\begin{align*}
    h(x)-h_m(x)=
    \begin{cases}
        0 & \text{ if }{N_x}\leq m-1,\\
        \sum_{k=m+1}^{N_x}|f_k(x)| & \text{ if } {N_x}>m-1.
    \end{cases}
\end{align*}
We furthermore see that
\begin{align*}
    h(x)-h_m(x)=\sum_{k=m+1}^{\infty}|f_k(x)|\One_{\{|x|>T_{k-1}\}},
\end{align*}
since $|x|>T_{k-1}$ if and only if $k\leq {N_x}$. We further define for $j,m\in\mathbb{N}$, $g_{m,j}(x):=\sum_{k=m+1}^j|f_k(x)|\One_{\{|x|>T_{k-1}\}}$, so $g_{m,j}\uparrow h-h_m$ pointwise as $j\to\infty$. To see why $g_{m,j}\longrightarrow h-h_m$ in $M_1$ as $j\to\infty$, we fix $T>0$ and estimate for $j>m$
\begin{align*}
    &\frac{1}{2T}\int\limits_{(-T,T)}|h-h_m-g_{m,j}|(x)\, dx = \sum_{k\geq j+1, T>T_{k-1}} \frac{1}{2T}\int\limits_{(-T,T)}|f_k(x)|\One_{\{|x|>T_{k-1}\}}\, dx\\
    \leq& \sum_{k\geq j+1, T>T_{k-1}} \frac{1}{2T}\int\limits_{(-T,T)}|f_k(x)|\, dx.
\end{align*}
Now if $T>T_{k-1}$ then by construction also $T>T_{k-1}>N_k$ and thus
\begin{align*}
    &\sum_{k\geq j+1, T>T_{k-1}} \frac{1}{2T}\int\limits_{(-T,T)}|f_k(x)|\, dx \leq \sum_{k\geq j+1, T>T_{k-1}} \left(||f_k||_{M_1}+2^{-k}\right)\\
    \leq& \sum_{k=j+1}^{\infty} ||f_k||_{M_1}+\sum_{k=j+1}^{\infty}2^{-k}.
\end{align*}
This gives
\begin{align*}
    ||h-h_m-g_{m,j}||_{M_1}\leq \sum_{k=j+1}^{\infty} ||f_k||_{M_1}+\sum_{k=j+1}^{\infty}2^{-k},
\end{align*}
and thus $\lim\limits_{j\to\infty}||h-h_m-g_{m,j}||_{M_1}=0$. We get
\begin{align*}
    ||g_{m,j}||_{M_1}\leq \sum_{k=m+1}^j||f_k||_{M_1}\leq \sum_{k=m+1}^{\infty}||f_k||_{M_1}\leq C \sum_{k=m+1}^{\infty}||f_k||_{X}\underset{m\to\infty}{\longrightarrow} 0
\end{align*}
and thus, since $||h-h_m||_{M_1}\leq ||h-h_m-g_{m,j}||_{M_1}+ ||g_{m,j}||_{M_1}$, we get $\lim\limits_{m\to\infty}||h-h_m||_{M_1}=0$. So invoking (B5) we obtain $||h||_X=\lim\limits_{m\to\infty}||h_m||_X \leq \sum_{k=1}^\infty ||f_k||_X<\infty$ and thus $h\in X$.\\
Similarly, it holds that $h_n-h_m\uparrow h-h_m$ and $h_n-h_m \longrightarrow h-h_m$ in $M_1$ as $n\to\infty$. Again invoking (B5), we observe that $||h_n-h_m||_X\longrightarrow ||h-h_m||_X$ as $n\to\infty$. We can estimate for $n,m\in\mathbb{N}, n>m$ 
\begin{align*}
    ||h_n-h_m||_X\leq  \sum_{k=m+1}^n||f_k||_X.
\end{align*}
Letting $n\to\infty$ we get 
\begin{align*}
    ||h-h_m||_X\leq \sum_{k=m+1}^{\infty}||f_k||_X,
\end{align*}
and hence $\lim\limits_{m\to\infty}||h-h_m||_X=0.$
Now define
\begin{align*}
f:=\sum\limits_{n=1}^\infty\mathds{1}_{[-T_n,T_n]\setminus [-T_{n-1},T_{n-1}]} \sum\limits_{k=1}^{n} f_k
\end{align*}
and
\begin{align*}
g_m:=\sum\limits_{k=1}^{m} f_k\mathds{1}_{\mathbb{R}\setminus[-T_{m-1},T_{m-1}]}+\sum\limits_{n=1}^{m-1}\mathds{1}_{[-T_n,T_n]\setminus [-T_{n-1},T_{n-1}]} \sum\limits_{k=1}^{n} f_k.
\end{align*}
It is clear that $|f|\leq h$ and $|f-g_m|\leq |h-h_m|$, hence $f\in X$ and $||f-g_m||_X\longrightarrow 0$ as $m\to\infty$. Now let $s_m:=\sum_{k=1}^mf_k$, then $s_m(x)-g_m(x)=0$ for all $x\notin[-T_{m-1}, T_{m-1}]$. In other words $s_m-g_m$ is compactly supported as well as locally integrable and therefore $||s_m-g_m||_{M_1}=0$ for all $m\in\mathbb{N}$. Since $X$ is an $M_1$-strong Besicovitch space, we obtain $||s_m-g_m||_X=0$ and hence, $||s_m-f||_X\leq ||s_m-g_m||_X+||g_m-f||_X\longrightarrow 0$ as $m\to\infty.$ It follows that $(X,\rho)$ is complete.
\end{proof}

\begin{remark}
    Let $W_p$ be a Weyl space. We already know that $(W_p,||\cdot||_{W_p})$ satisfies (B1)-(B4). Let $B\in\mathcal{B}(\mathbb{R})$ be open and bounded. Then we immediately see that $||\One_{B}||_{W_p}=0$, so if the $W_p$ spaces would satisfy (B5), then they would fall in category (i) of Theorem \ref{Dichotomy_BS}. However as is shown in  \cite[Chapter II, §3, p. 58]{BohrFølner1944}, Weyl spaces are not complete, hence they cannot satisfy (B5) and thus are not strong Besicovitch spaces.
\end{remark}
\noindent
We now turn to the completeness of $L_\infty$-Besicovitch spaces.

\begin{lemma}\label{Lemma_estimation_S_1}
    Let $(X,\rho)$ be an $L_\infty$-Besicovitch space. For $f\in X$ with $f\geq 0$ we define $g_f:=f\One_{[0,1]}$ as well as
    \begin{align*}
        G_f(t):=g_f\ast\One_{(-1,1)}(t)= \int_{-1}^1g_f(t-x)\,dx=\int_{t-1}^{t+1}g_f(s)\,ds.
    \end{align*}
    Then
    \begin{align*}
        \rho(G_f)\leq 2\rho(g_f) \qquad \forall f\geq 0.
    \end{align*}
\end{lemma}
\begin{proof}
    Let $f\in X$, with $f\geq 0$. For better readability, we write $g$ instead of $g_f$, as well as $G$ instead of $G_f$.\\
    By (B2) it is obvious that $g\in X$. We also know that $g\in L_1$, because if $\int_0^1 g(s)\,ds=\infty$, then $||g||_{M_1}=\infty$, which contradicts (B4).\\
    Now define
    \begin{align*}
        F:[-1,1]\to L_1, \qquad F(x)=\tau_{-x} g,
    \end{align*}
    with $\tau_{-x}g(t):=g(t-x)$.
    We now construct a sequence of simple functions $(F_n)_{n\in\mathbb{N}}$ converging uniformly in $L_1$ to $F$. For this we take a grid $-1=x_{0,n}<x_{1,n}<...<x_{m(n),n}=1$ with mesh size tending to $0$ as $n\to\infty$ and for $x\in[-1,1)$
    \begin{align*}
        F_n(x):=\sum_{k=1}^{m(n)} \One_{[x_{k-1,n}, x_{k,n})}(x) \tau_{-\xi_{k,n}}g, \qquad F_n(1):=F(1),
    \end{align*}
    with $\xi_{k,n}\in [x_{k-1,n},x_{k,n})$. Since $F$ is uniformly continuous on $[-1,1]$ (as translations are strongly continuous on $L_1$ and $||F(x)-F(y)||_{L_1}=||\tau_{x-y}g-g||_{L_1}\to0$ as $x\to y$) we get
    \begin{align*}
        \sup\limits_{x\in[-1,1]}||F_n(x)-F(x)||_{L_1}\underset{n\to\infty}{\longrightarrow}0.
    \end{align*}
    Thus $F$ is Bochner measurable and also Bochner integrable, because
    \begin{align*}
        \int_{-1}^1 ||F(x)||_{L_1}\,dx = 2||g||_{L_1}<\infty.
    \end{align*}
    Therefore the integral $\int_{-1}^1 \tau_{-x} g\,dx$ is well defined as a Bochner integral in $L_1$. Moreover, using a standard argument (testing with $L_\infty$-functions) one can show that $G$ is a representative of the integral $\int_{-1}^1 \tau_{-x} g\,dx$. Defining
    \begin{align*}
        G_n:=\int_{-1}^1 F_n(x)\,dx=\sum_{k=1}^{m(n)}(x_{k,n}-x_{k-1,n})\tau_{-\xi_{k,n}}g
    \end{align*}
    we get that 
    \begin{align*}
        G_n\underset{n\to\infty}{\overset{L_1}{\longrightarrow}}G,
    \end{align*}
    hence we can get a subsequence $(n_k)_{k\in\mathbb{N}}$ such that
    \begin{align*}
        G_{n_k}(t)\underset{k\to\infty}{\longrightarrow}G(t) \qquad\text{ for almost all }t\in\mathbb{R}.
    \end{align*}
    Moreover we estimate by (B2) and translation invariance of $\rho$
    \begin{align*}
        \rho(G_n)\leq \sum_{k=1}^{m(n)}(x_{k,n}-x_{k-1,n})\rho(\tau_{-\xi_{k,n}}g)=\sum_{k=1}^{m(n)}(x_{k,n}-x_{k-1,n})\rho(g)=2\rho(g).
    \end{align*}
    Now define
    \begin{align*}
        H_m:=\inf\limits_{k\geq m}G_{n_k}.
    \end{align*}
    Since $G_{n_k}\underset{k\to\infty}{\overset{a.e.}{\longrightarrow}}G$, we get $H_m\uparrow G$ a.e. and $\rho(H_m)\leq \rho(G_{n_m})\leq 2\rho(g)$. \\
    Furthermore we know that since $\supp g\subset [0,1]$, we get $\supp G_n\subset [-1,2]$ and $\supp G\subset [-1,2]$  and therefore also $H_m$ is compactly supported. Since also $H_m-G\in L_1$ we get
    \begin{align*}
        ||H_m-G||_{M_1}=0 \qquad \forall m\in\mathbb{N},
    \end{align*}
    so that (B5) gives
    \begin{align*}
        \rho(G)=\lim\limits_{m\to\infty}\rho(H_m)\leq 2\rho(g),
    \end{align*}
    which finishes the proof.
\end{proof}
\noindent
Note that this statement is trivial in the case of $M_1$-Besicovitch spaces, since both $g_f$ as well as $G_f$ are compactly supported and thus $||g_f||_{M_1}=||G_f||_{M_1}=0$, which, in the case of an $M_1$-Besicovitch space, is equivalent to $\rho(g_f)=\rho(G_f)=0$.
\begin{theorem}
\label{Completeness_L_infty_Besicovitch}
    Let $(X,\rho)$ be an $L_{\infty}$-Besicovitch space. Then the following statements are true:
    \begin{enumerate}
        \item $X\hookrightarrow S_1$,
        \item $(X,\rho)$ is complete and  $X/\{f\in X: f=0 \text{ a.e.}\}$ is a Banach space with norm $\|[f]\|_X:=\rho(|f|)$.
    \end{enumerate}
\end{theorem}

\begin{proof}
    We start with the proof of (i).\\
    It suffices to consider $f\geq 0$. We define $g_f$ and $G_f$ as in Lemma \ref{Lemma_estimation_S_1}. If $t\in[0,1]$, then $[0,1]\subset [t-1,t+1]$ and thus
    \begin{align*}
        G_f(t)=\int_0^1f(s)\,ds,
    \end{align*}
    which gives $\int_0^1f(s)\,ds \One_{[0,1]}\leq G_f$ and hence with Lemma \ref{Lemma_estimation_S_1} and (B2)
    \begin{align*}
        \rho(\One_{[0,1]})\int_0^1f(s)\,ds \leq \rho(G_f)\leq 2 \rho(g_f)\leq 2\rho(f).
    \end{align*}
    Thus we get
    \begin{align*}
        \int_0^1 f(s)\,ds \leq \frac{2}{\rho(\One_{[0,1]})}\rho(f).
    \end{align*}
    Note that we know $\rho(\One_{[0,1]})\ne 0$, since $X$ is an $L_\infty$-strong Besicovitch space.\\
    Let now $x\in \mathbb{R}$. If we apply the above reasoning to $\tau_x f$ we get by translation invariance of $\rho$
    \begin{align*}
        \int_x^{x+1} f(s)\,ds=\int_0^1 (\tau_x f)(s)\,ds \leq \frac{2}{\rho(\One_{[0,1]})}\rho(\tau_x f)=\frac{2}{\rho(\One_{[0,1]})}\rho(f).
    \end{align*}
    Taking the supremum over $x$ gives
    \begin{align*}
        ||f||_{S_1}\leq \frac{2}{\rho(\One_{[0,1]})}\rho(f)
    \end{align*}
    and thus $X\hookrightarrow S_1$.\\
    We now prove (ii).
    Let $(f_n)_{n\in\mathbb{N}}\subset X$ with $\sum_{k=1}^{\infty}\rho(|f_k|)<\infty$, then with (i) $\sum_{k=1}^\infty ||f_k||_{S_1}<\infty$, hence - by completeness of $S_1$ - $\sum_{k=1}^\infty |f_k|\in S_1$ as well as
    \begin{align*}
        \lim\limits_{n\to\infty}\sum_{k=1}^n |f_k|=\sum_{k=1}^\infty |f_k| \qquad\text{ in }S_1,
    \end{align*}
    which in turn gives $\lim\limits_{n\to\infty}\sum_{k=1}^n |f_k|=\sum_{k=1}^\infty |f_k|$ in $M_1$, because $S_1\hookrightarrow M_1$ (c.f. Lemma \ref{lemma_embedding_X}). Using (B1) and (B5) we get
    \begin{align*}
        \rho\left(\sum_{k=1}^\infty|f_k|\right)=\lim\limits_{n\to\infty}\rho\left(\sum_{k=1}^n|f_k|\right)\leq \sum_{k=1}^\infty \rho(|f_k|)<\infty.
    \end{align*}
    Hence $\sum_{k=1}^\infty |f_k| \in X$ and thus, since $\sum_{k=1}^\infty|f_k|\in S_1$ implies $\sum_{k=1}^\infty|f_k|<\infty$ a.e., $\sum_{k=1}^\infty f_k$ exists a.e. and it is in $X$ by (B2). Similarly we obtain for $m\in\mathbb{N}$
    \begin{align*}
        \rho\left(\sum_{k=m}^\infty|f_k|\right)=\lim\limits_{n\to\infty}\rho\left(\sum_{k=m}^n|f_k|\right)\leq \sum_{k=m}^\infty \rho(|f_k|)\underset{m\to\infty}{\longrightarrow}0.
    \end{align*}
    This shows $\sum_{k=1}^n f_k \underset{n\to\infty}{\longrightarrow} \sum_{k=1}^\infty f_k$ in $X$ and thus $(X,\rho)$ is complete.\\
\end{proof}
\noindent
Observe that in the above proof, for a series satisfying $\sum_{k=1}^{\infty}\rho(|f_k|)<\infty$, the embedding into $S_1$ ensured that the pointwise absolute sum is finite almost everywhere and locally integrable, and that its partial sums converge in $M_1$. This allowed us to apply (B5). Convergence in $M_1$ alone would not have ensured these properties of the pointwise sum, which is why the proof of Theorem \ref{Completeness_L_infty_Besicovitch} does not adapt easily to the setting of $M_1$-Besicovitch spaces.

\begin{remark}\label{remark_completeness_L_infty}
    We have the following converse of Theorem \ref{Completeness_L_infty_Besicovitch} (i): If $(X,\rho)$ is a translation-invariant strong Besicovitch space, then 
    \begin{align*}
        X\subset S_1 \text{ as sets} \implies (X,\rho) \text{ is an } L_\infty \text{-strong Besicovitch space.}
    \end{align*}
    Indeed if $X$ were an $M_1$-Besicovitch space, we would have $\{f\in M_1: ||f||_{M_1}=0\}\subset X$ and there exist functions $f$ for which $||f||_{M_1}=0$, but $||f||_{S_1}=\infty$, so $X\subset S_1$ cannot hold as sets. An example of such a function is given by 
    \begin{align*}
        f(x)=\sum_{n=1}^\infty n^2 \One_{[n^3, n^3+1/n]}(x),
    \end{align*}
    as is easily verified.

\end{remark}

\subsection{Convolution stability}
We now come to convolutions of functions in $L_\infty$-Besicovitch spaces with finite measures. Let $\mu$ be a finite measure on $(\mathbb{R},\mathcal{B}(\mathbb{R}))$ and $f\in\mathcal{M}$. Then we say that the classical convolution $T_\mu(f)$ of $f$ and $\mu$ is defined (and a.e. finite) if
\begin{align*}
    \int_\mathbb{R}|f(t-x)|\,\mu(dx)<\infty \text{ for a.e. }t\in\mathbb{R}, 
\end{align*}
in which case we write
\begin{align*}
    T_\mu(f)(t):=(f\ast \mu) (t)=\int_\mathbb{R}f(t-x)\,\mu(dx).
\end{align*}
Let $f\in S_1$, $\mu$ a finite measure on $(\mathbb{R}, \mathcal{B}(\mathbb{R}))$ and $m\in\mathbb{R}$. Then Fubini's Theorem gives
\begin{align*}
    \int_m^{m+1}\int_\mathbb{R}|f(x-y)|\,\mu(dy)\,dx \leq \mu(\mathbb{R})||f||_{S_1}<\infty.
\end{align*}
Covering $\mathbb{R}$ with intervals $[m,m+1]$, $m\in\mathbb{Z}$, the previous estimate shows that $\int_\mathbb{R}|f(x-y)|\,\mu(dy)<\infty$ a.e. and taking the supremum over all $m\in\mathbb{R}$ shows $||f\ast \mu||_{S_1}\leq \mu(\mathbb{R})||f||_{S_1}.$ Thus the classical convolution operator is a well-defined continuous operator on $S_1$. \\
Now if $(X,\rho)$ is an $L_\infty$-Besicovitch space, then $X\subset S_1$, by Theorem \ref{Completeness_L_infty_Besicovitch}, hence $f\ast\mu$ is defined for $f\in X$. Is it also in $X$? The following theorem will answer this question under additional assumptions on $f$.

\begin{theorem}
\label{X_conv_stable}
    Let $(X,\rho)$ be a translation-invariant strong Besicovitch space. 
    \begin{enumerate}
        \item Let $(X,\rho)$ be an $L_\infty$-Besicovitch space and let $f\in X$ with 
        \begin{align*}
            \lim\limits_{h\to0}\rho(|\tau_hf-f|)=0.
        \end{align*}
        Then $f\ast\mu\in X$ for every finite measure $\mu$ on $(\mathbb{R},\mathcal{B}(\mathbb{R}))$ and
        \begin{align*}
            \rho(|f\ast\mu|)\leq \mu(\mathbb{R})\rho(|f|).
        \end{align*}
        \item If for every $f\in X$ and every finite measure $\mu$ the classical convolution $f\ast\mu$ is defined and finite almost everywhere, then $X$ must necessarily be an $L_\infty$-Besicovitch space.
    \end{enumerate}
\end{theorem}

\begin{proof}
  
    We start with (i) and define $F:\mathbb{R}\to X$ with $F(y):=\tau_{-y}f$. The assumption $\lim\limits_{h\to0}\rho(|\tau_hf-f|)=0$, then yields that $F$ is continuous and hence Bochner measurable. 
    Since $\rho(|\tau_{-y}f|)=\rho(|f|)$, we have $\int_\mathbb{R}\rho(|F(y)|)\,\mu(dy)<\infty$, hence $F$ is Bochner integrable in $X$ and $\int_\mathbb{R}F(y)\,\mu(dy)\in X$. Further, by basic properties of the Bochner integral 
    \begin{align*}
        \rho\left(\left|\int_\mathbb{R}F(y)\,\mu(dy)\right|\right)\leq \int\limits_{\mathbb{R}}\rho(|F(y)|)\,\mu(dy)=\int\limits_{\mathbb{R}}\rho(|f|)\,\mu(dy)=\rho(|f|)\mu(\mathbb{R}).
    \end{align*}
    By Theorem \ref{Completeness_L_infty_Besicovitch} (i), the functionals $g\mapsto\int_m^{m+1}g(t)\varphi(t)\,dt$, $\varphi\in L_\infty([m,m+1])$, are bounded on $X$. A standard $L_\infty([m,m+1])$ testing argument therefore yields that for every $m\in\mathbb{Z}$ we have
    \begin{align*}
        \int_\mathbb{R}F(y)\,\mu(dy)=f\ast\mu \qquad \text{ a.e. on }[m,m+1].
    \end{align*}
    Taking the union over the unit intervals proves equality a.e. on $\mathbb{R}$. Hence $\int_\mathbb{R}F(y)\,\mu(dy)$ coincides a.e. with the classical convolution $T_\mu(f)$.\\
    (ii): Now assume that $X$ is not an $L_\infty$-Besicovitch space, but $f\ast\mu$ is still defined for every $f\in X$ and finite measure $\mu$. By Remark \ref{remark_completeness_L_infty}, there exists $f\in X\setminus S_1$. Then $\sup\limits_{n\in \mathbb{Z}}||f||_{L_1(n,n+1)}=\infty,$ so we find a sequence $(k_n)_{n\in\mathbb{N}}\subset \mathbb{Z}$ such that 
    \begin{align*}
        ||f||_{L_1(k_n, k_n+1)}>2^n \qquad \forall n\in\mathbb{N}.
    \end{align*}
    Let $\varepsilon>1$ and define now 
    \begin{align*}
        \varphi:=\sum_{n=1}^{\infty}\frac{1}{n^2}\One_{(-k_n-\varepsilon, -k_n+\varepsilon)}.
    \end{align*}
    It is obvious that $\varphi\in L_1$. So we can define the finite measure $\mu_\varphi(dx):=\varphi(x) \,dx$. Let now $0<\delta<\varepsilon$, then
    \begin{align*}
        &(|f|\ast\mu_\varphi)(\delta)=\int_\mathbb{R}|f|(\delta-y)\varphi(y)\,dy=\sum_{n=1}^\infty\frac{1}{n^2}\int\limits_{(k_n+\delta-\varepsilon, k_n+\delta+\varepsilon)}|f(y)|\,dy\\
        &\geq \sum_{n=1}^\infty\frac{1}{n^2}\int\limits_{(k_n, k_n+1)}|f(y)|\,dy\geq \sum_{n=1}^\infty \frac{2^n}{n^2}=\infty.
    \end{align*}
    This however shows that $|f|\ast \mu_\varphi$ is not finite on $(0,\varepsilon)$, which is a contradiction. \\ 
\end{proof}
\begin{remark}\label{remark_after_x_conv}
        The assumption of strong continuity of the translations $\lim\limits_{h\to0}\rho(|\tau_hf-f|)=0$ cannot be deduced from (B1)-(B5) alone, as e.g. $L_{\infty}$ does not fulfill it. To see this we take $f=\One_{[0,\infty)}$, then for $h>0$, $(\tau_hf-f)(x)=\One_{[-h,0)}(x)$ and hence $||\tau_hf-f||_{L_{\infty}}=1$, so the translation group cannot be strongly continuous in $L_{\infty}$. Since the classical convolution operator is obviously well-defined and continuous on $L_\infty$,  this example shows that while the assumption $\lim\limits_{h\to0}\rho(|\tau_hf-f|)=0$ is sufficient, it is not a necessary condition for the classical convolution to be well-defined and continuous. As was shown in \cite[Proposition 2.6]{AndreanoPicardello2009} the assumption of strong continuity of the translations does also not hold on the full $S_p$ or $M_p$ spaces. It holds however on the subspace of Stepanov almost periodic functions, which we will show in the next section.
\end{remark}

\section{L\'evy processes and their semigroups on almost periodic function spaces}
A L\'evy process $L=(L_t)_{t\ge 0}$ is a stochastic process, starting at $0$ with stationary and independent increments and a.s. c\`adl\`ag paths, i.e. right-continuous paths with left limits (see e.g. \cite{BrockwellLindner2024} or \cite{Sato1999} for a detailled discussion of Lévy processes). For a Lévy process $L$, the characteristic function $\widehat{\mathcal{L}(L_t)}$ can be given via the Lévy-Khintchine formula
\begin{align*}
    \widehat{\mathcal{L}(L_t)}(z)=e^{-t\psi(z)},
\end{align*}
with $\psi$ denoting the characteristic exponent, which is given by $\psi(z)=\frac{a}{2}z^2-i\gamma z+\int_{\mathbb{R}\setminus \{0\}}(1-e^{izy}+izy \One_{|y|<1})\,\nu(dy)$, where $a\geq 0$, $\gamma\in\mathbb{R}$ and $\nu$ being a measure on $\mathbb{R}\setminus\{0\}$ satisfying $\int_{\mathbb{R}\setminus\{0\}}(1\wedge y^2)\,\nu(dy)<\infty$. The characteristic triplet $(a,\gamma, \nu)$ determines the distribution of the process $L$ uniquely.\\
One can show that
\begin{align*}
    BUC(\mathbb{R})\ni f\mapsto (x\mapsto \mathbb{E}f(L_t+x))=:(P_tf)(x),\; t\ge 0, x\in\mathbb{R}
\end{align*}
defines a strongly continuous contraction semigroup $(P_t)_{t\geq 0}$ on $BUC(\mathbb{R})$ (see Lemma \ref{appendix_BUC_sg}).\\
We define
\begin{align*}
\mathcal{T}:=\{f:\mathbb{R}\to\mathbb{C}:f(t)=\sum_{k=1}^n\alpha_ke^{i\lambda_kt} \text{ for some }n\in\mathbb{N}, \alpha_1,...,\alpha_n\in\mathbb{C}, \lambda_1,...,\lambda_n\in\mathbb{R}\},
\end{align*}
to be the set of all (complex) valued trigonometric polynomials. The space of Bohr almost periodic functions $AP_{L_\infty}$ is then defined as $AP_{L_\infty}=\overline{\mathcal{T}}^{||\cdot||_\infty}$. We identify each element of $AP_{L_\infty}$ with its unique continuous Bohr almost periodic representative. Equivalently $AP_{L_\infty}$ is identified as the uniform closure of the trigonometric polynomials in $BUC$ (see e.g. \cite[Section 2.3, Section 3.2]{Corduneanu2009}).  In order for $P$ to be a strongly continuous contraction semigroup on $AP_{L_\infty}$ we therefore just have to show that $AP_{L_\infty}$ is invariant under $P_t$. We observe for $f(x)=\sum\limits_{k=0}^n \alpha_ke^{i\lambda_k x}\in \mathcal{T}$ that
\begin{align*}
    x\mapsto (P_tf)(x)=\sum\limits_{k=0}^n \alpha_k e^{i\lambda_kx}\mathbb{E}e^{i\lambda_kL_t}=\sum\limits_{k=0}^n \alpha_ke^{-t\psi(\lambda_k)} e^{i\lambda_kx}\in \mathcal{T},
\end{align*}
i.e. $P_t (\mathcal{T})\subset \mathcal{T}$. Since $(P_t)_{t\geq 0}$ is a contraction with respect to the supremum norm, we immediately get that $P_t(AP_{L_\infty})\subset AP_{L_\infty}$. Hence $(P_t)_{t\ge 0}$ defines a strongly continuous contraction semigroup on the space of Bohr almost periodic functions $AP_{L_\infty}$.\\
We want to extend the action of $P=(P_t)_{t\geq 0}$ on more general spaces of almost periodic functions, which we now define:
\begin{definition}
    Let $(X,\rho)$ be an $L_\infty$-Besicovitch function space. We define the space of all $\rho$\emph{-almost periodic} functions by
    \[
    AP_\rho:=\overline{\mathcal T}^{\,\rho},
    \]
    where the closure is taken with respect to the seminorm $f\mapsto \rho(|f|)$. Theorem \ref{Completeness_L_infty_Besicovitch} shows that, after a.e. identification, $AP_\rho$ is a Banach space as a closed subspace of $X/N_{\rho}$.
\end{definition}

\noindent
It is clear that the space of Bohr almost periodic functions $AP_{L_\infty}$ and the space of $p$-Stepanov almost periodic functions $AP_{S_p}$ can be recovered by taking the respective norm on $X$. Note that, in contrast to $AP_{L_\infty}$, elements of $AP_\rho$ in general do not need to admit a continuous representative as the example $f(x)=\One_{\bigcup_{k\in \mathbb{Z}}^\infty[k,k+1/2)}(x)\in AP_{S_1}$ shows.\\
Theorem \ref{X_conv_stable}(i) gives convolution stability and the corresponding norm estimate for translation-continuous functions. Continuity of translations is also relevant to the semigroup analysis, because for the deterministic Lévy process $L_t=t$, one has $P_tf=\tau_tf$, so strong continuity of this semigroup is equivalent to continuity of translations. Although this condition does not need to hold on the full ambient space $X$, as discussed in Remark \ref{remark_after_x_conv}, we now show that this condition always holds on $AP_\rho$.
\begin{lemma}
\label{cor_ap_conv_stable}
    Let $(X,\rho)$ be an $L_\infty$-Besicovitch space, then for every $f\in AP_\rho$ it holds $\lim\limits_{h\to0}\rho(|\tau_hf-f|)=0$. So $f\ast \mu \in AP_\rho$ for all $f\in AP_\rho$ and finite measures $\mu$ and
    \begin{align*}
        \rho(|f\ast\mu|)\leq \mu(\mathbb{R})\rho(|f|)
    \end{align*}
\end{lemma}
\begin{proof}
    Let $f\in \mathcal{T}$, then $f$ is uniformly continuous and thus with the proof of Lemma \ref{lemma_embedding_X}
    \begin{align*}
        \limsup\limits_{h\to0}\rho(|\tau_h f-f|)\leq \rho(\One_\mathbb{R}) \lim\limits_{h\to0}||\tau_h f-f||_\infty=0.
    \end{align*}
    Now let $f\in AP_\rho$, then for all $\varepsilon>0$ there exists an $f_\varepsilon\in \mathcal{T}$ such that $\rho(|f-f_{\varepsilon}|)<\varepsilon$. Hence by translation invariance of $\rho$ we obtain
    \begin{align*}
        \limsup\limits_{h\to0}\rho(|\tau_h f-f|)\leq \limsup\limits_{h\to0}\rho(|\tau_h f_{\varepsilon}-f_{\varepsilon}|)+2\rho(|f-f_\varepsilon|)\leq 2\varepsilon.
    \end{align*}
    As $\varepsilon>0$ was arbitrary, we conclude that $\lim\limits_{h\to0}\rho(|\tau_h f-f|)=0$. Hence, by Theorem \ref{X_conv_stable}(i), $f\ast \mu$ is defined for each $f\in AP_\rho$ and is in $X$. It is even in $AP_\rho$, since by Theorem \ref{X_conv_stable}(i) the mapping $AP_\rho \ni f\mapsto f\ast \mu$ is continuous and for $(f_n)_{n\in\mathbb{N}}\subset \mathcal{T}$ we also have $(f_n\ast\mu)_{n\in\mathbb{N}} \subset \mathcal{T}$.    
\end{proof}

\begin{lemma}\label{prop_M_AP} Let $(X,\rho)$ be an $L_\infty$-Besicovitch function space and
$AP_{L_\infty}$ be the space of Bohr almost periodic functions on $\mathbb{R}$. Then the following are true:
\begin{enumerate}
    \item $AP_\rho=\overline{AP_{L_\infty}}^{\rho}$.
    \item For each $f\in AP_\rho$, the mean value 
    \begin{align*}
        M(f):=\lim\limits_{t\to\infty}\frac{1}{2t}\int_{-t}^tf(s)\,ds
    \end{align*}
    exists and for all finite measures $\mu$ it holds that $$M(f\ast\mu)=\mu(\mathbb{R})M(f).$$
    \item The mapping $M:f\mapsto M(f)$ is in $(AP_\rho)'$ and $\|M\|_{(AP_\rho)'}=\frac{1}{\rho(\One_\mathbb{R})}$.
\end{enumerate}
\end{lemma}

\begin{proof}
    (i) With Lemma \ref{lemma_embedding_X} we get $AP_{L_\infty}\subset AP_\rho$ and thus $AP_\rho=\overline{\mathcal{T}}^\rho\subset \overline{AP_{L_\infty}}^\rho \subset \overline{AP_\rho}^\rho=AP_\rho$, which gives the claim.\\
    (ii) + (iii) It is clear that $AP_{\rho}\hookrightarrow B_1$, where $B_1:=\overline{\mathcal{T}}^{M_1}$ is the classical space of Besicovitch almost periodic functions. As $M$ is a well-defined and continuous operator on $B_1$ (see e.g. \cite[Theorem 3.1]{Corduneanu2009}), we obtain that $M\in (AP_\rho)'$. Furthermore for $f\in AP_{L_\infty}$ and a finite measure $\mu$
    \begin{align*}
        &M(f\ast\mu)=\lim\limits_{t\to\infty}\frac{1}{2t}\int_{-t}^t\int_\mathbb{R}f(s-x)\,\mu(dx)\,ds=\lim\limits_{t\to\infty}\int_\mathbb{R}\frac{1}{2t}\int_{-t}^tf(s-x)\,ds\,\mu(dx)\\
        &=\int_\mathbb{R}M(f)\,\mu(dx)=\mu(\mathbb{R})M(f),
    \end{align*}
    where we used Lebesgue's dominated convergence theorem with $||f||_\infty$ as majorant. By (i), continuity of $M(\cdot)$ and Lemma \ref{cor_ap_conv_stable} we conclude that $M(f\ast\mu)=\mu(\mathbb{R})M(f)$ holds true for all $f\in AP_\rho$ and all finite measures $\mu$.\\
    As $M(1)=1$ and $|M(f)|\leq ||f||_{M_1}$, we immediately get $\|M\|_{(B_1)'}= 1$ and that $\|M\|_{(AP_\rho)'}\geq \frac{1}{\rho(\One_\mathbb{R})}$. To prove $\|M\|_{(AP_\rho)'}\leq\frac{1}{\rho(\One_\mathbb{R})}$ we define for $t>0$, $\nu_t(dx):=\frac{1}{2t}\One_{[-t,t]}(x)dx$. Let $f\in \mathcal{T}$, i.e. $f(x)=\alpha_0+\sum_{k=1}^n \alpha_k e^{i\lambda_k x}$, with $\lambda_k\ne 0$ for all $k\in\{1,...,n\}$. Then for $x\in\mathbb{R}$ 
    \begin{align*}
        (f\ast\nu_t)(x)=\alpha_0+\sum_{k=1}^n \alpha_k e^{i\lambda_k x}\frac{1}{2t}\int_{-t}^t e^{-i\lambda_k y}\,dy = \alpha_0+\sum_{k=1}^n \alpha_k e^{i\lambda_k x}\frac{\sin(\lambda_k t)}{\lambda_k t}.
    \end{align*}
    Similarly we obtain $M(f)=\alpha_0$, which gives
    \begin{align*}
        ||(f\ast\nu_t)-M(f)\One_\mathbb{R}||_\infty\leq \sum_{k=1}^n |\alpha_k|\frac{1}{|\lambda_k|t}\underset{t\to\infty}{\longrightarrow}0
    \end{align*}
    and thus also $\rho(|(f\ast\nu_t)-M(f)\One_\mathbb{R}|)\underset{t\to\infty}{\longrightarrow}0$. Lemma \ref{cor_ap_conv_stable} additionally gives $\rho(|f\ast \nu_t|)\leq \rho(|f|)$ and hence
    \begin{align*}
        &\rho(\One_\mathbb{R})|M(f)|=\rho(|\One_\mathbb{R}M(f)|)\leq \rho(|(f\ast\nu_t)-M(f)\One_\mathbb{R}|)+\rho(|f\ast\nu_t|)\\
        &\leq \rho(|(f\ast\nu_t)-M(f)\One_\mathbb{R}|)+\rho(|f|).
    \end{align*}
    Letting $t\to\infty$ gives $\rho(\One_\mathbb{R})|M(f)|\leq\rho(|f|)$ for all $f\in \mathcal{T}$. Approximation by trigonometric polynomials, as well as continuity of $M(\cdot)$ gives $\rho(\One_\mathbb{R})|M(f)|\leq \rho(|f|)$ for all $f\in AP_\rho$, which yields $||M||_{(AP_\rho)'}\leq \frac{1}{\rho(\One_\mathbb{R})}$. Thus the proof is complete. Note that $\rho(\One_\mathbb{R})>0$ by (B4).
\end{proof} 
\begin{definition}\label{def_P_t}
    Let $(X,\rho)$ be an $L_\infty$-Besicovitch space and $L=(L_t)_{t\geq 0}$ be a Lévy process. We define $P_t:AP_{\rho}\to AP_{\rho}$ by 
    \begin{align*}
        f\mapsto P_tf=f\ast\tilde{\mu}_t,
    \end{align*}
    where $\tilde{\mu}_t=\mathcal{L}(-L_t)$, i.e. $(P_tf)(x)=\mathbb{E}[f(L_t+x)]$ for almost every $x\in\mathbb{R}$ and for all $f\in AP_{\rho}$. This family of operators is well-defined by Lemma \ref{cor_ap_conv_stable}.
\end{definition}
\noindent
Recall that the generator $(A,D(A))$ of a strongly continuous semigroup $P=(P_t)_{t\geq 0}$ on $AP_\rho$ is defined by
\[
D(A):=\left\{f\in AP_\rho:
\lim_{t\downarrow 0}\frac{P_tf-f}{t}
\text{ exists in }AP_\rho\right\}
\]
and
\[
Af:=\lim_{t\downarrow 0}\frac{P_tf-f}{t},
\qquad f\in D(A),
\]
where the limits are taken with respect to the norm induced by $\rho$.
\begin{theorem}\label{P_t_C_0_sg}
    The operator family $P=(P_t)_{t\ge 0}$ defines a strongly continuous contraction semigroup on $AP_\rho$ with $||P_t||_{L(AP_\rho, AP_\rho)}=1$ for all $t\geq 0$. Furthermore, $\mathcal{T}$ is an operator core of the generator $(A,D(A))$ of $P$. 
\end{theorem}
\begin{proof}
    Using Lemma \ref{cor_ap_conv_stable} we get that $P_t\in L(AP_\rho, AP_\rho)$ with $\|P_t\|_{L(AP_\rho, AP_\rho)}\leq1$. Equality follows from $P_t\One_\mathbb{R}=\One_\mathbb{R}$. As was already mentioned at the start of the section, $P$ is a strongly continuous contraction semigroup on $AP_{L_\infty}$ and leaves $\mathcal{T}$ invariant. Since the convolution operator is continuous on $AP_\rho$, a standard density argument yields that $P$ is a contraction semigroup on $AP_\rho$. To show that it is strongly continuous we estimate for $f\in AP_\rho$ and $f_\varepsilon\in \mathcal{T}$ with $\rho(|f-f_\varepsilon|)<\varepsilon$
    \begin{align*}
        \rho(|P_t f-f|)\leq \rho(|P_t (f -f_\varepsilon)|)+\rho(|P_t f_\varepsilon-f_\varepsilon|)+\rho(|f-f_\varepsilon|)\leq 2\varepsilon + \rho(\One_\mathbb{R})||P_t f_\varepsilon - f_\varepsilon||_\infty.
    \end{align*}
    The last term converges to $0$ as $P$ is a strongly continuous semigroup on $AP_{L_{\infty}}$, thus giving that $P$ defines a strongly continuous contraction semigroup on $AP_\rho$.\\
    To show that $\mathcal{T}$ is an operator core, we observe similarly to the start of the section that $P_t (\mathcal{T})\subset \mathcal{T}$. Furthermore for $f(x)=\sum\limits_{k=0}^n \alpha_ke^{i\lambda_k x}\in \mathcal{T}$ it holds that
    \begin{align*}
        \lim_{t\downarrow 0 } \frac{(P_tf)(x)-f(x)}{t}=\sum\limits_{k=0}^n \alpha_k \lim_{t\downarrow 0}\frac{e^{-t\psi(\lambda_k)}-1}{t} e^{i\lambda_kx}=-\sum\limits_{k=0}^n \alpha_k \psi(\lambda_k)e^{i\lambda_k x},
    \end{align*}
    where the limit is uniform in $x\in \mathbb{R}$ and hence by Lemma \ref{lemma_embedding_X} the limit also exists with respect to $\rho$. It follows that $\mathcal{T}\subset D(A)$ and that $\mathcal{T}$ is dense in $D(A)$ with respect to $\rho$. Since $\mathcal{T}$ is also invariant under $P$, \cite[Proposition II.1.7]{EngelNagel2000} gives that $\mathcal{T}$ is an operator core.
\end{proof}
\noindent
We next calculate $M(Af)$ for $f\in D(A)$ and study the long-term behaviour of $P$ on $AP_\rho$. This can be related to Doob-type convergence theorems for Markov semigroups $Q=(Q_t)_{t\geq 0}$ (see e.g. \cite[Theorem 4.6]{GerlachNittka2012}). Under suitable assumptions on $\Omega$ and $Q$ it holds
\begin{align*}
    Q_tf \underset{t\to\infty}{\longrightarrow}\int_\Omega f\, d\pi, \qquad \text{pointwise } \forall f\in B_b(\Omega),
\end{align*}
with $\pi$ being an invariant probability measure on $\Omega$, i.e. $\int Q_tf\,d\pi = \int f\,d\pi$. In the setting of non-trivial Lévy semigroups such an invariant probability measure on $\mathbb{R}$ cannot exist, which can be seen by applying the invariance identity to $f(x)=e^{i\lambda x}$ for $\lambda\in\mathbb{R}$. In our framework, Lemma \ref{prop_M_AP}(ii) shows that $M(P_t f)=M(f)$ and thus the function $f\mapsto M(f)$ takes the role of the integral functional $f\mapsto \int f\,d\pi$.\\
Another related result concerns convolution powers on compact groups (see e.g. \cite{KawadaIto1940} or \cite{Mustafayev2022}). Let $G$ be a compact metrizable abelian group with normalised Haar measure $m$. Under suitable assumptions on a probability measure $\mu$ on $G$, \cite[Theorem 8(2), Theorem 9, (51)]{KawadaIto1940} show that
\begin{align*}
    \lim_{n\to\infty}\sup\limits_{x\in G}\left|(\mu^{*n}*f)(x)-\int_G f\,dm\right|=0,\qquad \forall f\in C(G).
\end{align*}
Since $\mathcal L(L_n)=\mathcal L(L_1)^{*n}$ for $n\in\mathbb N$, this is related to the long-term behaviour of Lévy semigroups. The connection between the Bohr mean and integration with respect to normalised Haar measure is discussed in Remark 5.7(ii).
\begin{theorem}
\label{Limit_result_XAP}
    Let $(X,\rho)$ be an $L_{\infty}$-Besicovitch space and $AP_\rho$ the space of almost periodic functions with respect to $\rho$. Let $L$ be a L\'evy process and let $(A,D(A))$ be the generator of its semigroup on $AP_\rho$. 
    \begin{enumerate}
        \item It holds that $M(Af)=0$ for all $f\in D(A)$.
        \item $|\widehat{\mathcal{L}(L_1)}(z)|\ne 1$ for all $z\neq 0$ is equivalent to $\lim\limits_{t\to \infty}\rho(|P_tf-M(f)\One_\mathbb{R}|)=0$ for all $f\in AP_\rho$.
    \end{enumerate}
\end{theorem}
\begin{proof}
    (i) Let $f\in D(A)$ then Lemma \ref{prop_M_AP} (ii)+(iii) give
    \begin{align*}
        M(Af)=M\left(\lim\limits_{t\downarrow 0}\frac{P_tf-f}{t}\right)=\lim\limits_{t\downarrow 0}\frac{M(P_tf)-M(f)}{t}=0.
    \end{align*}    
    (ii) Assume $|\widehat{\mathcal{L}(L_1)}(z)|\ne 1$ for all $z\ne 0$. By \cite[Corollary 2.5]{BergerStrobel2026} we get that 
    \begin{align*}
        \lim_{t\to \infty}\|P_tf-M(f)\|_{\infty}=0 \qquad \forall f\in AP_{L_\infty}.
    \end{align*}
    Hence we can estimate
    \begin{align*}
        \limsup_{t\to \infty}\rho(|P_tf-M(f) \One_\mathbb{R}|)\leq\rho(\One_\mathbb{R})\lim_{t\to \infty}\|P_tf-M(f)\|_{\infty}=0 \qquad \forall f\in AP_{L_\infty}.
    \end{align*}
    Let $f\in AP_{\rho}$. For a fixed $\varepsilon>0$ we find an $f_\varepsilon\in \mathcal{T}$ such that $\rho(|f-f_{\varepsilon}|)\leq \varepsilon$. We conclude with Lemma \ref{prop_M_AP}(iii)
    \begin{align*}
        &\limsup_{t\to \infty}\rho(|P_tf-M(f)\One_\mathbb{R}|)\\
        \leq&\rho(\One_\mathbb{R})\lim_{t\to \infty}\|P_tf_{\varepsilon}-M(f_{\varepsilon})\|_{\infty}+\limsup_{t\to \infty}\rho(|P_t(f-f_{\varepsilon})|)+\rho(\One_\mathbb{R})|M(f)-M(f_\varepsilon)|\\
        \leq &2\varepsilon.
    \end{align*}
    As $\varepsilon>0$ was taken arbitrarily we conclude that $\lim\limits_{t\to \infty}\rho(|P_tf-M(f)\One_\mathbb{R}|)=0$.\\
    Assume now that there exists a $z_0\ne 0$ with $1=|\widehat{\mathcal{L}(L_1)}(z_0)|=e^{-\rm{Re}(\psi(z_0))}$. This implies $\rm{Re}(\psi(z_0))=0$. Define now $f_{z_0}(x):=e^{iz_0x}$, then $f_{z_0}\in \mathcal{T}\subset AP_\rho$ and $M(f_{z_0})=0$. Furthermore $P_tf_{z_0}(x)=e^{-t\psi(z_0)}e^{iz_0x}$ and thus $\rho(|P_tf_{z_0}-M(f_{z_0})\One_\mathbb{R}|)=e^{-t\rm{Re}(\psi(z_0))}\rho(\One_\mathbb{R})=\rho(\One_\mathbb{R})$. Since by (B4), $\rho(\One_\mathbb{R})>0$, we get that $\lim\limits_{t\to \infty}\rho(|P_tf-M(f)\One_\mathbb{R}|)=0$ for all $f\in AP_\rho$ cannot hold, which completes the proof.
\end{proof}
\begin{remark}\label{remark_after_conv_xap}
\begin{enumerate}
    \item The condition $|\widehat{\mathcal{L}(L_1)}(z)|\ne 1$ for all $z\neq 0$ is equivalent to $\mathcal{L}(L_1)$ not being a lattice distribution (see e.g. \cite[Theorem 2.1.4]{Lukacs1970}).
    \item Defining $\mathbb{T}=\{z\in\mathbb{C}: |z|=1\}$ and $\iota:\mathbb{R}\to \mathbb{T}^\mathbb{R}$, with $\iota(x)=(e^{i\xi x})_{\xi\in\mathbb{R}}$, the Bohr compactification of $\mathbb{R}$ is defined as $\mathbb{R}_B:=\overline{\iota(\mathbb{R})}$, where the closure is taken with respect to the product topology, and is a compact abelian group. \cite[Theorem 2.25, Remark 2.26]{AndresBersaniGrande2006} now show that $f\in AP_{L_\infty}$ if and only if there exists a unique $F\in C(\mathbb{R}_B)$ such that $f=F\circ\iota$. Furthermore it holds $\sup\limits_{x\in\mathbb{R}}|f(x)|=\sup\limits_{z\in\mathbb{R}_B}|F(z)|$, i.e.
    \begin{align*}
        AP_{L_\infty}\cong C(\mathbb{R}_B).
    \end{align*}
    One can furthermore show that for $f=F\circ\iota$ it holds $M(f)=\int_{\mathbb{R}_B}F\, dm$ with $m$ being the unique normalised Haar measure on $\mathbb{R}_B$ (see e.g. \cite[Part 2, §1, (5)]{Folner1954}), so again $M$ takes the role of the invariant integral functional in the classical theory. In general $f\in AP_\rho$ do not need to have a continuous representative, so this identification via $C(\mathbb{R}_B)$ does not describe $AP_\rho$ in general.
    \item Under suitable assumptions, classical ratio limit theorems for Lévy semigroups describe convergence of quotients of semigroup values to quotients of Lebesgue integrals (see e.g. \cite[Theorem 15]{KnopovaSchilling2013}). Theorem \ref{Limit_result_XAP} provides an almost periodic counterpart, with the invariant Bohr mean $M$ taking the role of the integral functional $f\mapsto \int_\mathbb{R}f(x)\,dx$. More precisely, let $|\widehat{\mathcal{L}(L_1)(z)}|\ne 1$ for all $z\ne 0$ and let $f,g\in AP_\rho$, with $g$ being real-valued and $g\geq c$ a.e. for some $c>0.$ We then claim that for fixed $s\geq 0$
    \begin{align*}
        \lim\limits_{t\to\infty}\rho\left(\left|\frac{P_tf}{P_{t+s}g}-\frac{M(f)}{M(g)}\One_\mathbb{R}\right|\right)=0,
    \end{align*}
    with the quotient being taken pointwise a.e. The assumptions on $g$ ensure that $P_{t+s}g\geq c$ a.e. and $M(g)\geq c$, which also implies $\frac{P_tf}{P_{t+s}g}\in X$. Furthermore
    \begin{align*}
        \rho\left(\left|\frac{P_tf}{P_{t+s}g}-\frac{M(f)}{M(g)}\One_\mathbb{R}\right|\right)\leq \frac{1}{c}\rho\left(\left|P_tf-M(f)\One_\mathbb{R}\right|\right)+\frac{|M(f)|}{cM(g)}\rho\left(\left|P_{t+s}g-M(g)\One_\mathbb{R}\right|\right)
    \end{align*}
    and both terms tend to $0$ as $t\to\infty$ by Theorem \ref{Limit_result_XAP}(ii), which yields the claim. The choice $g=1$ recovers Theorem \ref{Limit_result_XAP}(ii). In the case of $f,g\in AP_{L_\infty}$ we can replace the lower bound assumptions on $g$ by $M(g)\ne 0$, since uniform convergence of $P_{t+s}g$ to $M(g)\ne 0$ ensures that for sufficiently large $t$, $|(P_{t+s}g)(x)|\geq |M(g)|/2$ for all $x\in\mathbb{R}$.
\end{enumerate}
\end{remark}

\subsection{Mapping properties of L\'evy semigroups into $AP_{L_\infty}$}\mbox{}\\
In this section we analyse under which conditions $P_t$ maps $AP_\rho$ to $AP_{L_\infty}$ for an underyling $L_\infty$-Besicovitch space $(X,\rho)$. 
\begin{lemma}\label{lemma_start_mapping_property}
    Let $(X,\rho)$ be an $L_\infty$-Besicovitch space and $P=(P_t)_{t\geq 0}$ be the semigroup from Definition \ref{def_P_t}. Then for each fixed $t\geq 0$, the point evaluation 
    \begin{align*}
        \tilde{\ell}_t:AP_{L_\infty}\to \mathbb{C}, \quad f\mapsto (P_tf)(0). 
    \end{align*}
    is well-defined. Further the following assertions are equivalent:
    \begin{enumerate}
        \item $P_t(AP_\rho)\subset AP_{L_\infty}$, i.e. for every $f\in AP_\rho$ there exists a Bohr almost periodic representative of $P_tf$.
        \item The operator $P_t:(AP_\rho, \rho)\to (AP_{L_\infty}, ||\cdot||_\infty)$ is bounded.
        \item There exists a $C_t>0$ such that $|\tilde{\ell}_t(f)|\leq C_t \rho(|f|)$ for all $f\in AP_{L_\infty}$.
    \end{enumerate}
    Under these conditions $\tilde{\ell}_t$ has a unique bounded linear extension $\ell_t\in (AP_\rho)'$. Furthermore $||P_t||_{L(AP_\rho, AP_{L_\infty})}=||\ell_t||_{(AP_\rho)'}$.
\end{lemma}
\begin{proof}
    Note first that since $P_t$ preserves Bohr almost periodicity and Bohr almost periodic functions are continuous, pointwise evaluation, as is done in $\tilde{\ell}_t$ is well-defined on $AP_{L_\infty}$.\\
    (i) $\implies$ (ii): Let $f_n,f\in AP_{\rho}$ with $\rho(|f_n-f|)\underset{n\to\infty}{\longrightarrow} 0$ and assume there exists a $g\in AP_{L_\infty}$ such that $||P_tf_n-g||_\infty\underset{n\to\infty}{\longrightarrow} 0$, which implies $\rho(|P_tf_n-g|)\underset{n\to\infty}{\longrightarrow} 0$. By Lemma \ref{cor_ap_conv_stable} we get $\rho(|P_tf_n-P_tf|)\underset{n\to\infty}{\longrightarrow} 0$ and thus $g=P_tf$ a.e. The closed graph theorem gives then (ii). \\
    (ii) $\implies$ (iii): This follows immediately from the estimate
    \begin{align*}
        |\tilde{\ell}_t(f)|\leq ||P_tf||_\infty\leq ||P_t||_{L(AP_\rho, AP_{L_\infty})}\rho(|f|), \qquad \forall f\in AP_{L_\infty}.
    \end{align*}
    (iii) $\implies$ (i): By translation invariance of $\rho$ we get
\begin{align*}
    ||P_tf||_\infty=\sup\limits_{x\in\mathbb{R}}|P_t(\tau_x f)(0)|=\sup\limits_{x\in\mathbb{R}}|\widetilde{\ell}_t(\tau_xf)|\leq C_t \rho(|\tau_x f|) = C_t \rho(|f|)
\end{align*}
for all $f\in AP_{L_\infty}$. Now let $f\in AP_\rho$ and $(f_n)_{n\in\mathbb{N}}\subset\mathcal{T}$ such that $\rho(|f_n-f|)\underset{n\to\infty}{\longrightarrow}0$. The previous estimate gives
\begin{align*}
    ||P_t f_n - P_tf_m||_\infty\leq C_t \rho(|f_n-f_m|) \qquad \forall n,m \in\mathbb{N},
\end{align*}
which implies that $(P_tf_n)_{n\in\mathbb{N}}$ is a Cauchy sequence in $AP_{L_\infty}$ and thus $(P_tf_n)_{n\in\mathbb{N}}$ converges uniformly to some $h\in AP_{L_\infty}$. Since $P_t$ is continuous on $AP_\rho$ and since uniform convergence implies convergence with respect to $\rho$, we get $h=P_tf$ a.e. In particular $P_tf$ has a Bohr almost periodic representative and $P_t(AP_\rho)\subset AP_{L_\infty}$.\\
The proof of (iii) $\implies$ (i) shows that we may define for $f\in AP_\rho$, $\ell_t(f):=(P_tf)(0)=\lim\limits_{n\to\infty}(P_tf_n)(0)$, with $f_n\in AP_{L_\infty}$ for all $n\in\mathbb{N}$ and where the point evaluation refers to the unique continuous Bohr almost periodic representative of $P_tf$. Using now (ii) yields that $\ell_t:(AP_\rho,\rho)\to \mathbb{C}$ is a unique bounded linear extension of $\tilde{\ell}_t$.\\ Finally a density argument as well as the estimate in (ii) $\implies$ (iii) give $||\ell_t||_{(AP_\rho)'}\leq ||P_t||_{L(AP_\rho, AP_{L_\infty})}$. For the reverse inequality we get by boundedness of the operator $\ell_t$ that $||P_tf||_\infty=\sup\limits_{x\in\mathbb{R}}|\ell_t(\tau_xf)|\leq ||\ell_t||_{(AP_\rho)'}\rho(|f|)$, which concludes the proof.
\end{proof}
\noindent
The strong-Feller property $P_t:B_b(\mathbb{R})\to C_b(\mathbb{R})$ looks similar to the property that $P_t:(AP_\rho,\rho)\to (AP_{L_\infty}, ||\cdot||_{\infty})$ being bounded. We now give an example, which shows that $P$ satisfying the strong-Feller property is not enough to conclude $P_t(AP_\rho)\subset AP_{L_\infty}$.
\begin{example}\label{example_Gamma}
    Let $L$ be a Gamma-process with density $p_t(y)=\frac{1}{\Gamma(t)}y^{t-1}e^{-y}\One_{(0,\infty)}(y)$. \cite[Theorem~2.2]{Hawkes1979} shows that the semigroup based on this Gamma-process satisfies the strong-Feller property. Now choose $0<t<a<1$ and define for $x\notin\mathbb{Z}$
    \begin{align*}
        f_a(x)=\frac{1}{|\sin(\pi x)|^{a}},
    \end{align*}
    and $f_a(x)=C$ for some $\infty>C>0$ for every $x\in\mathbb{Z}$. As $f_a$ is $1$-periodic and in $L_1((0,1))$, there exists a sequence of trigonometric polynomials converging to $f_a$ in $L_1((0,1))$ (see e.g. \cite[p. 34]{BohrFølner1944}). By periodicity this convergence also holds with respect to $S_1$ and thus $f_a\in AP_{S_1}$. However for $1/2>x>0$ we estimate 
    \begin{align*}
        P_tf_a(x)\geq \frac{1}{\Gamma(t)}\int_0^xf_a(x+y)y^{t-1}e^{-y}\,dy \geq \frac{x^{-a}e^{-1/2}}{(2\pi)^a \Gamma(t)}\int_0^x y^{t-1}\,dy\geq  c x^{t-a}\underset{x\downarrow 0}{\longrightarrow}\infty,
    \end{align*}
    for some constant $c>0$ and thus $P_tf_a$ is essentially unbounded and $\|P_tf_a\|_{\infty}<\infty$ cannot hold.
\end{example}

\noindent
The preceding example shows that the strong Feller property alone does not ensure that $P_t$ maps $AP_\rho$ into $AP_{L_\infty}$. We now seek sufficient conditions on the transition densities for this mapping property. By Lemma \ref{lemma_start_mapping_property} and the continuous embedding $AP_\rho\hookrightarrow S_1$, it suffices to establish boundedness on $S_1$ of the corresponding convolution functional at the origin. We therefore introduce these functionals and study their boundedness and their behaviour under convolution. These results will be used in Theorem \ref{theorem5.9} to show that the existence of a bounded transition density at some time $t_0>0$ implies that $P_t:AP_\rho\to AP_{L_\infty}$ is continuous for all $t\geq 2t_0$.

\begin{definition}
    For $p\in L_1$ with $p\geq 0$ we define
    \begin{align*}
        D(T_p):=\left\{f\in S_1: \int_\mathbb{R}|p(-y)f(y)|\,dy<\infty\right\}
    \end{align*}
    and 
    \begin{align*}
        T_p: D(T_p)\to \mathbb{C}, \qquad f\mapsto\int_\mathbb{R}p(-y)f(y)\,dy=(f\ast p)(0).
    \end{align*}
    We use the convention that $T_p\in (S_1)'$ means that $D(T_p)=S_1$ and that $T_p$ is bounded.
\end{definition}

\begin{lemma}\label{lemma5.6}
Let $p\in L_1\cap L_\infty$ be a probability density and $\mu$ be a probability measure. 
\begin{enumerate}
    \item If $p\in BV\cap C$, then it holds that
    \begin{align*}
        \sum\limits_{k\in \mathbb{Z}}\max_{x\in [k,k+1]}p(x)<\infty.
    \end{align*}
    \item If $\int\limits_{\mathbb{R}}|x|p(x)dx<\infty$, then
    \begin{align*}
        \sum\limits_{k\in \mathbb{Z}}\max_{x\in [k,k+1]}(p\ast p)(x)<\infty.
    \end{align*}
    \item If $T_p\in (S_1)'$ then $T_{p\ast \mu}\in (S_1)'$ and
    $$\|T_{p\ast \mu}\|_{(S_1)'}\leq \|T_{p}\|_{(S_1)'}.$$
\end{enumerate}
\end{lemma}
\begin{proof}
(i) We know that $\int\limits_{\mathbb{R}} p(x)\,dx=1=\sum\limits_{k\in \mathbb{Z}} \int_{(k,k+1]}p(x)\,dx=\sum\limits_{k\in \mathbb{Z}}p(\xi_k)$ for some sequence $(\xi_k)_{k\in \mathbb{Z}}$ with $\xi_k\in [k,k+1]$. By the continuity of $p$ we know that there exists a sequence $(x_k)_{k\in \mathbb{Z}}$ such that $x_k\in [k,k+1]$ with $\max\limits_{x\in [k,k+1]}p(x)=p(x_k)$. We conclude that
\begin{align*}
    \sum\limits_{k\in \mathbb{Z}} \max_{x\in [k,k+1]}p(x)=&\sum\limits_{k\in \mathbb{Z}} p(x_k)\\
    =&\sum\limits_{k\in \mathbb{Z}} (p(x_k)-p(\xi_k))+\sum\limits_{k\in \mathbb{Z}}p(\xi_k)\\
    =&\sum\limits_{k\in \mathbb{Z}} |p(x_k)-p(\xi_k)|+1\\
    \leq& \|    p\|_{BV}+1.
\end{align*}
(ii) Since translations are strongly continuous in $L_1$, the assumption $p\in L_1\cap L_\infty$ gives that $p\ast p\in C_b$. Let $k\in\mathbb{N}$ and $|x|\geq k$. We estimate
\begin{align*}
   ( p\ast p)(x)=&\int\limits_{\mathbb{R}} p(x-y)p(y)dy\\
    =&\int\limits_{|y|\leq k/2} p(x-y)p(y)dy+\int\limits_{|y|> k/2} p(x-y)p(y)dy\\
    \leq&\|p\|_{\infty}\left(\,\int\limits_{|y|\leq k/2} p(x-y)dy+\int\limits_{|y|> k/2} p(y)dy\right).
\end{align*}
Substituting $x-y=z$ in the first integral and using that $|x-z|\leq k/2 \implies |z|\geq |x|-|x-z|\geq k/2$ gives
\begin{align*}
    \int\limits_{|y|\leq k/2} p(x-y)\,dy=\int\limits_{|x-z|\leq k/2} p(z)\,dz\leq \int\limits_{|z|\geq k/2} p(z)\,dz.
\end{align*}
Thus\begin{align*}
    (p\ast p)(x)\leq 2\|p\|_{\infty} \int\limits_{|z|\geq k/2} p(z)\,dz, \qquad \text{ whenever }|x|\geq k.
\end{align*}
We write
\begin{align*}
    \sum\limits_{k\in \mathbb{Z}} \max_{x\in [k,k+1]}(p\ast p)(x)\leq&2 ||p||_\infty+\sum\limits_{k\in  \mathbb{N}} \left(\max_{x\in [k,k+1]}(p\ast p)(x)+\max_{x\in [-k-1,-k]}(p\ast p)(x)\right)\\
    \leq&2||p||_\infty+4\|p\|_{\infty}\sum\limits_{k\in  \mathbb{N}} \int\limits_{|z|\geq k/2} p(z)\,dz.
\end{align*}
The term $\sum\limits_{k\in  \mathbb{N}} \int\limits_{|z|\geq k/2} p(z)dz$ is finite, if, and only if, $\int\limits_{\mathbb{R}}|x|p(x)dx<\infty$, which was our assumption. Hence, we proved that
\begin{align*}
    \sum\limits_{k\in \mathbb{Z}} \max_{x\in [k,k+1]}(p\ast p)(x)<\infty.
\end{align*}
(iii) It is clear that in the situation of (iii) we get $p\ast\mu\in L_1\cap L_\infty$. We also know that for $f\in S_1$, $f\ast\mu\in S_1$ and $\|f\ast\mu\|_{S_1}\leq \|f\|_{S_1}$ (see the comment before Theorem \ref{X_conv_stable}). We estimate for $f\in S_1$
\begin{align*}
    &\int_\mathbb{R}(p\ast\mu)(-x)|f(x)|\,dx=\int_\mathbb{R}\int_\mathbb{R}p(-x-y)|f(x)|\,\mu(dy)\,dx\\
    =&\int_\mathbb{R}p(-z)\left(\int_\mathbb{R}|f(z-y)|\,\mu(dy)\right)dz =T_p(\mu\ast |f|)\\
    \leq& ||T_p||_{(S_1)'}||\mu\ast |f|\,||_{S_1} \leq ||T_p||_{(S_1)'}||f||_{S_1}<\infty,
\end{align*}
which shows that $D(T_{p\ast\mu})=S_1$ as well as $|T_{\mu\ast p}(f)|\leq ||T_p||_{(S_1)'}||f||_{S_1}$. Taking the supremum over all $f\in S_1$ with $||f||_{S_1}\leq 1$ gives the inequality in (iii).
\end{proof}
\noindent
For the proof of the next lemma we utilise Wiener Amalgam space theory (see e.g. \cite{Heil2003, Feichtinger1981, Feichtinger1986} for a deeper discussion of Wiener Amalgam spaces). For $1\leq p,q\leq\infty$ the Wiener Amalgam space $W(L_p,L_q)$ is defined as $W(L_p,L_q):=\{f\in \mathcal{M}: ||f||_{W(L_p,L_q)}<\infty\}$ with 
\begin{align*}
    ||f||_{W(L_p,L_q)}:=||x\mapsto ||f||_{L_p([x,x+1])}||_{L_q}.
\end{align*}
The discrete Wiener Amalgam space $W(L_p, \ell_q)$ is defined similarly by the norm $||f||_{W(L_p,\ell_q)}:=\left(\sum_{k\in\mathbb{Z}} ||f||_{L_p([k,k+1])}^q\right)^{1/q}$. The spaces $W(L_p,\ell_q)$ and $W(L_p,L_q)$ coincide as sets with equivalent norms (see e.g. \cite[Theorem 11.6.7]{Heil2003}).
For a normed space $(X,||\cdot||_X)$ consisting of measurable functions, its \emph{associate space} (or \emph{Köthe dual}) $X^\times$ is defined by (see e.g \cite[Definition I.2.3]{BennettSharpley1988})
\begin{align*}
    ||g||_{X^\times}:=\sup\limits_{f\in X, ||f||_X\leq 1}\int_\mathbb{R}|g(x)f(x)|\,dx,\qquad X^\times:=\left\{g\in \mathcal{M}: ||g||_{X^\times}<\infty\right\}.
\end{align*}
Since $S_1=W(L_1,L_\infty)$, \cite[Lemma 2.5 b)]{GrochenigHeilOkoudjou2002} gives us that $(S_1)^\times=W(L_\infty, \ell_1)$ as sets with equivalent norms. 
\begin{lemma}\label{lemma_char_T_in_S_1}
Let $p\in L_1$ be a probability density. Then the following statements are equivalent
\begin{enumerate}
    \item $T_p\in (S_1)'$,
    \item $p(-\cdot)\in (S_1)^\times$,
    \item $\sum\limits_{k\in \mathbb{Z}} \|p\|_{L_\infty([k,k+1])}<\infty$.
\end{enumerate}
\end{lemma}
\begin{proof}
    (i) $\implies$ (ii): Assume that $T_p\in (S_1)'$. Then for $f\in S_1$
    \begin{align*}
        \int_\mathbb{R}|p(-x)f(x)|\,dx=T_p(|f|)\leq ||T_p||_{(S_1)'}||f||_{S_1}<\infty.
    \end{align*}
    Taking the supremum over all $f\in S_1$ with $||f||_{S_1}\leq 1$ gives by definition of the associate space norm $||p(-\cdot)||_{(S_1)^\times}\leq ||T_p||_{(S_1)'}$.\\
    (ii) $\implies$ (i): Let $p(-\cdot)\in (S_1)^\times$, then by definition of the associate space norm (testing with $f/||f||_{S_1}$, when $||f||_{S_1}>0$) we get for $f\in S_1$
    \begin{align*}
        \int_\mathbb{R}|p(-x)f(x)|\,dx\leq ||p(-\cdot)||_{(S_1)^\times}||f||_{S_1}<\infty.
    \end{align*}
    Thus $D(T_p)=S_1$ and $|T_p(f)|\leq ||p(-\cdot)||_{(S_1)^\times}||f||_{S_1}$, which gives $T_p\in (S_1)'$.\\
    (ii) $\iff$ (iii): Since $(S_1)^\times=W(L_\infty, \ell_1)$ as sets with equivalent norms, we obtain
    \begin{align*}
        p(-\cdot)\in W(L_\infty,\ell_1)\iff \sum_{k\in\mathbb{Z}}||p(-\cdot)||_{L_\infty([k,k+1])}=\sum_{k\in\mathbb{Z}}||p||_{L_\infty([k,k+1])}<\infty,
    \end{align*}
    which finishes the proof.
\end{proof}
\begin{theorem}\label{theorem5.9}
    Let $L=(L_t)_{t\ge 0}$ be a L\'evy process such that there exists a $t_0>0$ such that $L_{t_0}$ has a density $p_{t_0} \in L_1\cap L_\infty$. For an $L_\infty$-Besicovitch space $(X,\rho)$ we define $P_t$ as in Definition \ref{def_P_t}. Then 
    \begin{align*}
        T_{p_{t}}\in (S_1)' \text{ and } P_{t}:AP_{\rho}\to AP_{L_\infty} \text{ is continuous}
    \end{align*}
     for all $t\geq 2t_0$.
\end{theorem}
\begin{proof}
    We first note that by the convolution semigroup property of Lévy processes existence of a probability density $p_{t_0}$ implies existence of a probability density for all $t\geq t_0$. Let $\tilde{p}_{t_0}:=p_{t_0}(-\cdot)$. Since reflection is an isometry in $S_1$, we get in the case of $T_{p_{t_0}}\in (S_1)'$ that also $T_{\tilde{p}_{t_0}}\in (S_1)'$ and $||T_{p_{t_0}}||_{(S_1)'}=||T_{\tilde{p}_{t_0}}||_{(S_1)'}$.
    Let $(a,\gamma,\nu)$ be the characteristic triplet of the L\'evy process $L$. We denote by $L^{(1)}$ the L\'evy process generated by $(a,\gamma,\nu|_{(-1,1)})$ and by $L^{(2)}$ a L\'evy process generated by $(0,0,\nu|_{\mathbb{R}\setminus(-1,1)})$, where we assume that $L^{(1)}$ and $L^{(2)}$ are independent. It is easy to see that $\mathcal{L}(L_t)=\mathcal{L}(L_t^{(1)} + L_t^{(2)})$ for all $t>0$. $L^{(2)}$ is a compound Poisson process, from which we conclude that the probability measure of $L^{(2)}_{t_0}$ has a discrete part with an atom at $0$, which implies that $L_{t_0}^{(1)}$ has a density $p^{(1)}_{t_0} \in L_1\cap L_\infty$; indeed for $A\in\mathcal{B}(\mathbb{R})$ we have 
    \begin{align*}
        P(L^{(1)}_{t_0}\in A)P(L_{t_0}^{(2)}=0)=P(L^{(1)}_{t_0}\in A, L^{(2)}_{t_0}=0)\leq P(L_{t_0}\in A).
    \end{align*}
    Since $L^{(2)}$ is a compound Poisson process and thus $P(L_{t_0}^{(2)}=0)\geq e^{-t_0\nu(\{|x|\geq 1\})}>0$ and since $L$ has a density at time $t_0$, we see that $L^{(1)}_{t_0}$ must be absolutely continuous and therefore has a density $p_{t_0}^{(1)}$. Furthermore the inequality above also implies $p_{t_0}^{(1)}e^{-t_0\nu(\{|x|\geq 1\})}\leq p_{t_0}$ a.e., which shows that $p_{t_0}^{(1)}\in L_1\cap L_\infty$. Moreover by \cite[Corollary 11.14]{BrockwellLindner2024} we have
    \begin{align*}
        \int\limits_{\mathbb{R}} |x|p_{t_0}^{(1)}(x)\,dx<\infty,
    \end{align*}
     as the support of the corresponding L\'evy measure is bounded. Using Lemma \ref{lemma5.6}(ii) we obtain that
    \begin{align*}
        \sum_{k\in\mathbb{Z}}\max\limits_{x\in[k,k+1]}(p_{t_0}^{(1)}\ast p_{t_0}^{(1)})(x)<\infty,
    \end{align*}
    which is - using Lemma \ref{lemma_char_T_in_S_1} - equivalent to 
    \begin{align*}
        T_{p_{2t_0}^{(1)}}=T_{p_{t_0}^{(1)}\ast p_{t_0}^{(1)}}\in (S_1)'.
    \end{align*}
    Since $p_{2t_0}=p_{2t_0}^{(1)}\ast \mathcal{L}(L_{2t_0}^{(2)})$, Lemma \ref{lemma5.6}(iii) implies $||T_{p_{2t_0}}||_{(S_1)'}\leq||T_{p_{2t_0}^{(1)}}||_{(S_1)'}$. The convolution semigroup property of Lévy processes as well as again Lemma \ref{lemma5.6}(iii) gives
    \begin{align*}
        ||T_{p_t}||_{(S_1)'}\leq ||T_{p_{2t_0}}||_{(S_1)'}\leq||T_{p_{2t_0}^{(1)}}||_{(S_1)'}\qquad \forall t\geq 2t_0.
    \end{align*}
    Thus for $f\in AP_{L_\infty}$ we estimate
    \begin{align*}
        |(P_tf)(0)|=|T_{\tilde{p}_t}(f)|\leq ||T_{\tilde{p}_t}||_{(S_1)'}||f||_{S_1}\leq C_X||T_{p_t}||_{(S_1)'}\rho(|f|)
    \end{align*}
    for some $C_X>0$. Lemma \ref{lemma_start_mapping_property} shows that this implies $P_t:AP_\rho\to AP_{L_\infty}$ being continuous for all $t\geq 2t_0$.
\end{proof}
\begin{remark}
    \begin{enumerate}
        \item The bounded-density assumption in Theorem \ref{theorem5.9} is satisfied by many familiar Lévy processes. In \cite[Proposition 6]{KnopovaSchilling2013} it is shown that a Lévy process $L$ has a transition density $p_t\in L_1\cap L_\infty$ for all $t>0$ if and only if $e^{-t\psi}\in L_1$ for all $t>0$. Another well-verifiable sufficient condition for a Lévy process $L$ having a transition density $p_t\in L_1\cap L_\infty$ for all $t>0$ is the Hartman-Wintner condition $\lim_{|\xi|\to\infty}\frac{\operatorname{Re}\psi(\xi)}{\log(1+|\xi|)}=\infty$ (see e.g. \cite[Introduction]{KnopovaSchilling2013}). For Theorem \ref{theorem5.9} it is however enough if the transition density exists and is in $L_\infty$ for some time $t_0$. The same argument as in the proof of \cite[Proposition 6]{KnopovaSchilling2013} shows that 
        \begin{align*}
            \exists t_0>0: \mathcal{L}(L_{t_0})(dx)=p_{t_0}(x)dx \text{ with }p_{t_0}\in L_\infty \iff \exists s>0: e^{-s\psi}\in L_1. 
        \end{align*}
        For Lévy processes with a nonzero Gaussian component, the Lévy–Khintchine formula gives $\operatorname{Re}\psi(\xi)\geq c\xi^2$ for some $c>0$ and large $\xi$. For nondegenerate real $\alpha$-stable processes, \cite[Theorem 14.15]{Sato1999} yields $\operatorname{Re}\psi(\xi)=c|\xi|^\alpha$ for some $c>0$. Hence, in both cases, $e^{-t\psi}\in L_1$ for every $t>0$.
        \item The Gamma process from Example \ref{example_Gamma} shows that the integrability of a transition density may depend on the time $t$. Its density satisfies
        \begin{align*}
            p_t\in L_\infty\quad\Longleftrightarrow\quad t\geq1, \qquad p_t\in L_2\quad\Longleftrightarrow\quad t>\frac{1}{2}.            
        \end{align*}
        Thus, at a fixed time $t_0$, $p_{t_0}\in L_1\cap L_2$ is strictly weaker than $p_{t_0}\in L_1\cap L_\infty$. However, the existence of an $L_1\cap L_2$ transition density at some positive time is equivalent to the existence of an $L_1\cap L_\infty$ transition density at some positive time. Indeed, every bounded probability density belongs to $L_2$, while the convolution semigroup property and Young’s inequality give
        \[
        p_{2t_0}=p_{t_0}*p_{t_0}\in L_1\cap L_\infty,
        \qquad
        \|p_{2t_0}\|_\infty\leq\|p_{t_0}\|_{L_2}^2<\infty,
        \]
        if $p_{t_0}\in L_1\cap L_2$. Combining Theorems \ref{Limit_result_XAP} and \ref{theorem5.9} yields the following uniform convergence result. By the preceding observation, it also applies when $p_{t_0}\in L_1\cap L_2$, with $2t_0$ in place of $t_0$.
    \end{enumerate}
\end{remark}

\begin{corollary}\label{cor_limit_theorem_uniform}
    Let $f\in AP_{\rho}$ and let $L=(L_t)_{t\ge 0}$ be a L\'evy process such that there exists a $t_0>0$ with the distribution of $L_{t_0}$ being absolutely continuous with density $p_{t_0}\in L_1\cap L_\infty$. Then $P_tf\in AP_{L_\infty}$ for all $t\geq 2t_0$ and
    \begin{align*}
        \lim_{t\to\infty}\|P_tf-M(f)\|_{\infty}=0.
    \end{align*}
\end{corollary}
\begin{proof}
    Theorem \ref{theorem5.9} gives that $P_t:AP_\rho\to AP_{L_\infty}$ is continuous for $t\geq 2t_0$. Applying the semigroup property of $(P_t)_{t\geq 0}$ we get for $t\geq 2t_0$ and $f\in AP_\rho$
    \begin{align*}
        P_tf-M(f)\One_\mathbb{R}=P_{2t_0}(P_{t-2t_0}f-M(f)\One_\mathbb{R})
    \end{align*}
    and thus
    \begin{align*}
        ||P_tf-M(f)\One_\mathbb{R}||_\infty\leq ||P_{2t_0}||_{L(AP_\rho, AP_{L_\infty})} \rho(|P_{t-2t_0}f-M(f)\One_\mathbb{R}|).
    \end{align*}
    The last term converges to $0$ by Theorem \ref{Limit_result_XAP}; note that the assumption $|\widehat{\mathcal{L}(L_1)}(z)|\ne 1$ for all $z\ne 0$ is satisfied, because $L_{t_0}$ has a density and therefore $|\widehat{\mathcal{L}(L_{t_0})}(z)|\ne 1$ for all $z\ne 0$. Using $1>|\widehat{\mathcal{L}(L_{t_0})}(z)|=e^{-t_0 \rm{Re}(\psi(z))}$, we see that this also holds at time $t=1$. Thus the proof is complete.
\end{proof}
\appendix
\section{}
For completeness, we show that the transition operators introduced at the start of section~5 form a strongly continuous contraction semigroup on $BUC(\mathbb{R})$. The proof follows closely the arguments in \cite[Theorem 31.5]{Sato1999}.
\begin{lemma}\label{appendix_BUC_sg}
    Let $L=(L_t)_{t\geq 0}$ be a Lévy process and define $P_tf:= f\ast \mathcal{L}(-L_t)=\mathbb{E}(f(L_t+\cdot ))$. Then $(P_t)_{t\geq 0}$ is a strongly continuous contraction semigroup on $(BUC(\mathbb{R}), ||\cdot||_\infty)$.
\end{lemma}
\begin{proof}
    Let $t\geq 0$ and $f\in BUC(\mathbb{R})$. Then for $x,y\in\mathbb{R}$
    \begin{align*}
        |(P_tf)(x+y)-(P_tf)(x)| \leq \mathbb{E}|f(L_t+x+y)-f(L_t+x)|\leq \sup\limits_{z\in\mathbb{R}}|f(z+y)-f(z)|,
    \end{align*}
    which together with $||P_tf||_\infty\leq ||f||_\infty$ implies $P_tf\in BUC(\mathbb{R})$ and that $P_t$ is a contraction. Since it is immediately clear that $P_t$ is linear, we get $P_t\in L(BUC(\mathbb{R}), BUC(\mathbb{R}))$. The fact that $P_0f=f$ and $P_{t+s}f=P_tP_sf$ follows immediately from the convolution semigroup property of the Lévy process $L$. It remains to prove that $(P_t)_{t\geq 0}$ is strongly continuous. Let $f\in BUC(\mathbb{R})$ and $\varepsilon>0$. By uniform continuity we find a $\delta>0$ such that $|f(x+y)-f(x)|<\varepsilon$ for all $x\in\mathbb{R}$ and $|y|<\delta$.
    Let $t> 0$ and $x\in\mathbb{R}$. We get 
    \begin{align*}
        |(P_tf)(x)-f(x)|=&|\mathbb{E}(f(L_t+x)-f(x))| \\
        \leq&\mathbb{E}(|f(L_t+x)-f(x)|\One_{|L_t|<\delta})+\mathbb{E}(|f(L_t+x)-f(x)|\One_{|L_t|\geq \delta})\\
        \leq&\varepsilon + 2||f||_\infty P(|L_t|\geq \delta)
    \end{align*}
    Since $L_t\underset{t\downarrow 0}{\overset{a.s.}{\longrightarrow}}L_0=0$, the last summand converges to $0$ as $t\downarrow0$. This shows $||P_tf-f||_\infty \underset{t\downarrow0}{\longrightarrow}0$, which finishes the proof.
\end{proof}

\section*{Acknowledgements}
The authors are grateful to Alexander Lindner and René Schilling for their support, insightful comments, and many fruitful discussions, which have substantially improved both the content and the presentation of this paper. The authors would also like to thank Lenny Neyt for many helpful discussions.

\end{document}